\documentclass[11pt]{amsart}

\usepackage[utf8]{inputenc}
\usepackage[T1]{fontenc}
\usepackage{amsmath, amssymb, amsthm, mathtools}
\usepackage{mathrsfs}
\usepackage{enumitem}
\usepackage[margin=1.25in]{geometry}
\usepackage[colorlinks=true,allcolors=blue]{hyperref}
\usepackage{tikz}
\usetikzlibrary{arrows.meta,calc,fit,backgrounds,decorations.pathreplacing,intersections}
\colorlet{ink}{blue!40!cyan!24!black!84!gray}
\colorlet{teal}{teal!82!black!90!gray}
\colorlet{rust}{red!55!orange!65!black!86!gray}
\colorlet{slate}{cyan!35!blue!18!gray!78!black}
\usepackage{wrapfig}
\usepackage[capitalize,nameinlink]{cleveref}

\makeatletter
\newcommand{\smallfigurecaption}{\def\@captionfont{\normalfont\small}}
\makeatother

\theoremstyle{plain}
\newtheorem{theorem}{Theorem}[section]
\newtheorem{lemma}[theorem]{Lemma}
\newtheorem{proposition}[theorem]{Proposition}

\newtheorem{observation}[theorem]{Observation}

\theoremstyle{definition}

\theoremstyle{remark}
\newtheorem*{remark}{Remark}

\newcommand{\bZ}{\mathbb{Z}}
\newcommand{\bQ}{\mathbb{Q}}
\newcommand{\bR}{\mathbb{R}}

\newcommand{\cF}{\mathcal{F}}
\newcommand{\cG}{\mathcal{G}}
\newcommand{\cH}{\mathcal{H}}
\newcommand{\cL}{\mathcal{L}}
\newcommand{\cT}{\mathcal{T}}
\newcommand{\cA}{\mathcal{A}}

\newcommand{\cR}{\mathcal{R}}
\newcommand{\cB}{\mathcal{B}}

\DeclareMathOperator{\conv}{conv}

\newcommand{\hull}[1]{\conv\!\left(#1\right)}
\DeclareMathOperator{\HD}{HD}
\DeclareMathOperator{\sd}{sd}

\newcommand{\cupp}{\smile}

\newcommand{\eps}{\varepsilon}

\title{The planar Hadwiger--Debrunner \texorpdfstring{$(4,3)$}{(4,3)} number equals \texorpdfstring{$4$}{4}}
\author{Dohyeon Lee}
\thanks{This work was supported by the Institute for Basic Science (IBS-R029-C1) and the National Research Foundation of Korea (NRF) grant funded by the Korea government (MSIT) (RS-2026-25473635).}
\address{Department of Mathematical Sciences, KAIST, Daejeon, South Korea and Discrete Mathematics Group, Institute for Basic Science (IBS), Daejeon, South Korea}
\email{dohyeon@kaist.ac.kr}


\begin{document}

\begin{abstract}
    We show that the planar Hadwiger--Debrunner $(4,3)$ number equals $4$: every finite family of convex sets in the plane in which some three of any four intersect can be pierced by four points, and there is such a family that cannot be pierced by three points.
\end{abstract}

\maketitle

\section{Introduction}\label{sec:intro}

A family $\cF$ of sets has the \emph{$(p,q)$ property} if among every $p$ members of $\cF$, some $q$ have nonempty intersection. A \emph{piercing set} (or \emph{transversal}) of $\cF$ is a set of points meeting every member of $\cF$, and its minimum size is the \emph{piercing number} $\tau(\cF)$.
In 1957, Hadwiger and Debrunner~\cite{HD1957} conjectured that for all integers $p\geq q\geq d+1$, the piercing number of a finite family of at least $p$ nonempty compact convex sets in $\bR^d$ with the $(p,q)$ property is bounded by a constant depending only on $p$, $q$, and $d$. We write $\HD_d(p,q)$ for the least such constant, and $\HD(p,q)$ when $d=2$.
Alon and Kleitman~\cite{AK1992} proved the conjecture using the fractional Helly theorem of Katchalski and Liu~\cite{KL1979}, linear programming duality, and weak $\varepsilon$-nets~\cite{ABFK1992}.

Helly's theorem~\cite{Helly1923} gives $\HD_d(d+1,d+1)=1$. Hadwiger and Debrunner~\cite{HD1957} determined $\HD_d(p,q)=p-q+1$ in the range $(d-1)p<d(q-1)$.
The first planar case outside this range is $(p,q)=(4,3)$. Examples of Danzer and Gr\"unbaum, described in~\cite[p.~123]{DGK1963}, give the lower bound $\HD(4,3)\geq 3$. See Tancer~\cite{Tancer2013} for more examples.
Alon and Kleitman~\cite[Section~3]{AK1992} gave an upper bound of $345$, Kleitman, Gy\'arf\'as, and T\'oth~\cite{KGT2001} improved it to $13$, and McGinnis~\cite{McG2022} to $9$. We determine the exact value.

\begin{theorem}\label{thm:upper}
    Every finite family of nonempty convex sets in the plane with the $(4,3)$ property can be pierced by four points.
\end{theorem}

\begin{theorem}\label{thm:lower}
    There exists a finite family of nonempty convex sets in the plane with the $(4,3)$ property that cannot be pierced by three points.
\end{theorem}

The proof of Theorem~\ref{thm:upper} in Section~\ref{sec:upper}. Assuming no four points pierce the family, we attach to each configuration of four points a member it misses, and see how triples of members wind around the four points. This gives cocycles on the configuration space $(S^2)^4$ representing the four generators of its second cohomology, and the $(4,3)$ property forces a relation between them contradicting the structure of the cohomology ring. Theorem~\ref{thm:lower} is proved in Section~\ref{sec:lower} by an explicit family of fifteen polygons with five-fold symmetry.

Before reaching four, we obtained the upper bounds $8$, $6$, and $5$ by one common scheme carried out with tools of increasing strength: eight points by elementary convexity, six points by planar homology, and five points by Brouwer's fixed-point theorem. These proofs are independent of the argument of Section~\ref{sec:upper}, and we present them in Section~\ref{sec:weaker_upper}.

\section{The upper bound}\label{sec:upper}

Throughout the paper, a \emph{family} $\cF$ is a finite family of nonempty convex sets in the plane. By the standard reduction (replace each member by the convex hull of one point chosen from every nonempty intersection of members in which it takes part), we may assume that the members of $\cF$ are compact convex polygons.
\smallskip

We begin with elementary observations on planar $(4,3)$ families. They are also used in Section~\ref{sec:weaker_upper}.

\begin{observation}\label{obs:pairwise_intersecting}
    Let $\{Z\}\cup \cT$ be a family with the $(4,3)$ property such that $\cT$ is nonempty and pairwise intersecting. If $Z \cap T_1 \cap T_2 = \emptyset$ for all distinct $T_1, T_2 \in \cT$, then $\bigcap\cT\neq\emptyset$.
\end{observation}

\begin{proof}
    For distinct $T_1, T_2, T_3 \in \cT$, the $(4,3)$ property of $\{Z, T_1, T_2, T_3\}$ yields $T_1 \cap T_2 \cap T_3 \neq \emptyset$. Thus $\bigcap\cT\neq\emptyset$ by Helly's theorem.
\end{proof}

\begin{observation}\label{obs:star}
    Let $\cF$ be a family of at least four sets with the $(4,3)$ property that is not pairwise intersecting. Then there exists a member $C\in \cF$ such that $\cF\setminus \{C\}$ is pairwise intersecting. Moreover, let
    \[
    \cG = \{ G \in \cF \setminus\{C\} : G \cap C \neq \emptyset \},\quad \cL = \cF \setminus (\{C\} \cup \cG), \quad \text{and}\quad K = \bigcap \cL.
    \]
    Then $K$ is nonempty, every $G \in \cG$ intersects $K$, and every $\cT \subseteq \cG$ with $C \cap T_1 \cap T_2 = \emptyset$ for all distinct $T_1, T_2 \in \cT$ satisfies $K \cap \bigcap \cT \neq \emptyset$.
\end{observation}

\begin{proof}
    The disjointness graph on $\cF$ has no two vertex-disjoint edges and no triangle, so its edges form a star.
    Choose $C$ to be its center; then $\cL$ is nonempty. The rest follows from applying Observation~\ref{obs:pairwise_intersecting} with $Z=C$ and the pairwise intersecting family $\cL \cup \cT$.
\end{proof}

\subsection{Reduction to pairwise intersecting families}\label{sec:reduction}

We reduce Theorem~\ref{thm:upper} to the following statement on pairwise intersecting sets, which are no longer required to be convex.

\begin{theorem}\label{thm:upper_reduction}
    Let $\cF$ be a finite family of contractible compact planar polyhedra with the $(4,3)$ property and nonempty, path-connected pairwise intersections. Then $\tau(\cF)\leq 4$.
\end{theorem}

\begin{proof}[Proof of Theorem~\ref{thm:upper} from Theorem~\ref{thm:upper_reduction}]
    We may assume $|\cF|\geq 4$; if $\cF$ is pairwise intersecting, Theorem~\ref{thm:upper_reduction} applies directly. Otherwise, let $C, \cG, \cL, K$ be as in Observation~\ref{obs:star}.

    \noindent\begin{minipage}{\linewidth}
    \setlength{\parindent}{\normalparindent}
    \setlength{\intextsep}{3pt}
    \begin{wrapfigure}{r}{.36\linewidth}
        \centering
        \setlength{\captionindent}{0pt}
        \setlength{\abovecaptionskip}{4pt}
        \begin{tikzpicture}[x=1.06cm,y=1.06cm,font=\small]
            \fill[black!6] (0,0)--(0.3,-0.8)--(3,-1)--(4,0)--cycle;
            \filldraw[fill=cyan!13,draw=cyan] (0,0)--(0.3,-0.8)--(1.3,-0.7)--(1,0)--cycle;
            \filldraw[fill=red!13,draw=red] (4,0)--(3,-1)--(2.7,-0.4)--cycle;
            \draw[gray,densely dashed] (-0.3,0)--(4.4,0);
            \draw[cyan,thick] (1,0)--(4,0.8) (1,0)--(4,0.4);
            \draw[red,thick] (4,0)--(4,0.8);
            \fill[black] (1,0) circle(1.6pt) node[above] {$a$} (4,0) circle(1.6pt) node[above right] {$b$};
            \node at (0.6,-0.4) {$C$}; \node at (3.3,-0.5) {$K$};
            \node[gray] at (2,-0.5) {$D$};
            \node[gray] at (-0.4,0) {$\ell$};
            \draw[->,black] (2,0)--(2,0.4) node[above] {$n$};
        \end{tikzpicture}
        \makeatletter\def\@captionfont{\normalfont\footnotesize}\makeatother
        \caption{We clip sets by the convex hull $D$ of $C$ and $K$.}
        \label{fig:clip}
    \end{wrapfigure}
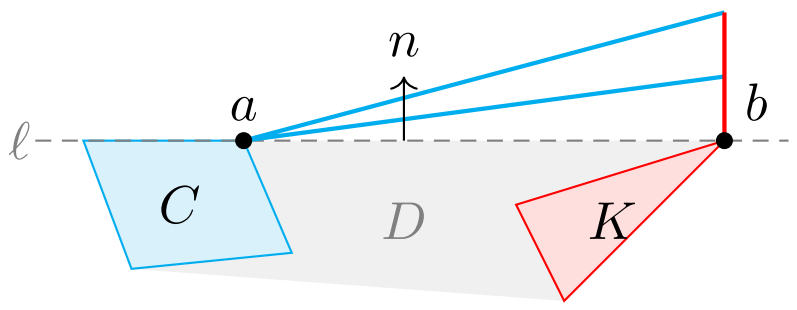

    By Observation~\ref{obs:star}, two members of $\cF$ intersect if and only if they intersect in $C$ or in $K$. Hence, by Helly's theorem, the intersection pattern of $\cF$ does not change if we replace each member $F$ by $F \cap D$, where $D = \conv(C \cup K)$.

    Let $\ell$ be a supporting line of $D$ and $[a,b]$ a segment in $\ell$ such that $a \in C$, $b \in K$, and the interior of $[a,b]$ meets neither $C$ nor $K$ (Figure~\ref{fig:clip}). Let $n$ be a normal vector of $\ell$ pointing outward from $D$. Let $\cF'$ be the family obtained by replacing $C$ by two sets $C_1$, $C_2$, and each member $L \in \cL$ by $L'$, where
    \end{minipage}
    \[
    C_i = C \cup [a, b+i n] \quad\text{ for } i=1,2\quad \text{and}\quad L' = L \cup [b, b+2 n].
    \]
    Then $\cF'$ is a family of contractible compact planar polyhedra with the $(4,3)$ property and nonempty, path-connected pairwise intersections. By Theorem~\ref{thm:upper_reduction}, $\cF'$ can be pierced by four points. Moving any points outside $D$ to $a$ or $b$ (if $C$ is not already pierced inside $D$, then at least two points lie outside $D$, since $C_1\cap C_2=C$) yields four points piercing $\cF$.
\end{proof}

\subsection{Winding cocycles}\label{sec:winding}

Assume toward a contradiction that Theorem~\ref{thm:upper_reduction} fails for a family $\cF$ of contractible compact planar polyhedra with the $(4,3)$ property and nonempty, path-connected pairwise intersections; that is, for each quadruple $(p_1,p_2,p_3,p_4)$ of points in $\bR^2$, some member of $\cF$ contains none of them. We work on the one-point compactification $S^2=\bR^2\cup\{\infty\}$, and set $X=(S^2)^4$ with coordinate projections $\pi_j:X\to S^2$ for $j=1,2,3,4$.
For each $A \in \cF$, the open set $U_A=X\setminus \bigcup_{j=1}^4 \pi_j^{-1}(A)$ consists of the quadruples missing $A$, and the sets $\{U_A\}_{A \in \cF}$ cover the compact space $X$. Choose an open disk $\Omega \subset \bR^2$ containing all members of $\cF$, and a triangulation of $S^2$ having $\infty$ as a vertex, fine enough that the faces containing $\infty$ miss $\Omega$ and the cells of the induced product cell complex on $X$ have diameter less than half a Lebesgue number of $\{U_A\}_{A \in \cF}$. Then for each cell $F$, the union of all closed cells containing $F$ lies in a single $U_A$; in words, quadruples near $F$ miss a common member. We fix one such member $l_F \in \cF$ and define $\Lambda(F) = \{l_E : \emptyset \neq E \subseteq F\}$. Note that each member in $\Lambda(F)$ misses all four coordinates throughout $F$, and $F \subseteq G$ implies $\Lambda(F) \subseteq \Lambda(G)$. We call the members of $\Lambda(F)$ the \emph{labels} of $F$.
\smallskip

Choose a base point in each $A\in \cF$. For each ordered pair $(A,B)$, fix a path from the base point of $A$ to that of $B$ inside $A\cup B$, the reverse path for $(B,A)$, and the constant path for $A=B$. For an ordered triple $(A,B,C)$, concatenating $A\to B\to C\to A$ produces an oriented loop in $A\cup B\cup C$, and we write $w(ABC;y) \in \bZ$ for its winding number around $y \in S^2 \setminus(A\cup B\cup C)$. Note that it does not depend on the choice of base points and paths.
The winding numbers have the following properties.

\begin{enumerate}[label=(\roman*)]
    \item\label{it:winding-local} $w(ABC;y)$ is alternating in $(A,B,C)$, locally constant in $y$, and zero for $y \notin \Omega$.
    \item\label{it:winding-cocycle} For all $A,B,C,D \in \cF$ and $y \notin A\cup B\cup C\cup D$,
    \[
    w(BCD;y) - w(ACD;y) + w(ABD;y) - w(ABC;y) = 0,
    \]
    since the four loops traverse each path once in each direction.
    \item\label{it:winding-zero} If $A\cap B\cap C \neq \emptyset$, then the loop contracts in $A\cup B\cup C$, so $w(ABC;y)=0$ identically.
    \item\label{it:01or0-1} If $A\cap B\cap C = \emptyset$, then either $w(ABC;y)\in\{0,+1\}$ for all $y$, or $w(ABC;y)\in\{0,-1\}$ for all $y$.
\end{enumerate}\vspace{-0.5em}

\begin{figure}[htbp]
\centering
\begin{tikzpicture}[font=\small,line join=round,line cap=round,x=1.19cm,y=1.08cm]
  \coordinate (pab) at (0,2.4);
  \coordinate (pac) at (-1.7,-1.5);
  \coordinate (pbc) at (1.9,-1.4);
  \coordinate (a1) at (1,2);
  \coordinate (a2) at (0.3,1.4);
  \coordinate (a3) at (-1,0.2);
  \coordinate (a4) at (-0.9,-1);
  \coordinate (b1) at (0.9,1.2);
  \coordinate (b2) at (1.2,-1);
  \coordinate (c1) at (-1.5,-0.5);
  \coordinate (c2) at (0.2,-0.3);
  \coordinate (c3) at (1.7,-0.2);
  \coordinate (xab) at (intersection of a1--a2 and pab--b1);
  \coordinate (xac) at (intersection of a3--a4 and c1--c2);
  \coordinate (xbc) at (intersection of b1--b2 and c2--c3);
  \fill[black!7] (xac)--(a3)--(a2)--(xab)--(b1)--(xbc)--(c2)--cycle;
  \draw[teal,line width=.7pt] (pab)--(a1)--(a2)--(a3)--(a4)--(pac);
  \draw[rust,line width=.7pt] (pab)--(b1)--(b2)--(pbc);
  \draw[slate,line width=.7pt] (pac)--(c1)--(c2)--(c3)--(pbc);
  \draw[ink,line width=1.7pt] (xac)--(a3)--(a2)--(xab)--(b1)--(xbc)--(c2)--cycle;
  \draw[ink,line width=1.7pt,-{Stealth[length=7pt]}] (a3)--($(a3)!.6!(a2)$);
  \draw[ink,line width=1.7pt,-{Stealth[length=7pt]}] (b1)--($(b1)!.55!(xbc)$);
  \draw[ink,line width=1.7pt,-{Stealth[length=7pt]}] (c2)--($(c2)!.55!(xac)$);
  \foreach \p in {pab,pac,pbc} \draw[ink,fill=white,line width=.7pt] (\p) circle (1.9pt);
  \foreach \p in {xab,xac,xbc} \fill[ink] (\p) circle (2pt);
  \node[above] at (pab) {$p_{AB}$};
  \node[below left,inner sep=1pt] at (pac) {$p_{AC}$};
  \node[below right,inner sep=1pt] at (pbc) {$p_{BC}$};
  \draw[slate,line width=.4pt] (xab)--(1.3,1.7);
  \node[right,inner sep=2pt] at (1.3,1.7) {$x_{AB}$};
  \draw[slate,line width=.4pt] (xac)--(-1.5,0);
  \node[left,inner sep=2pt] at (-1.5,0) {$x_{AC}$};
  \draw[slate,line width=.4pt] (xbc)--(1.7,0.1);
  \node[right,inner sep=2pt] at (1.7,0.1) {$x_{BC}$};
  \node[teal] at (-1.2,1.2) {$\alpha\subset A$};
  \node[rust] at (1.9,0.9) {$\beta\subset B$};
  \node[slate] at (0.1,-0.8) {$\gamma\subset C$};
  \node at (0.1,0.4) {$w=\eps$};
  \node at (3,2) {$w=0$};
\end{tikzpicture}
\caption{Proof of~\ref{it:01or0-1}. Three paths between pairwise intersections may cross each other; trimming them at $x_{AB}$, $x_{AC}$, $x_{BC}$ leaves a Jordan curve (thick). All points in its interior see the same winding number $\eps=\pm1$.}
\label{fig:winding}
\end{figure}
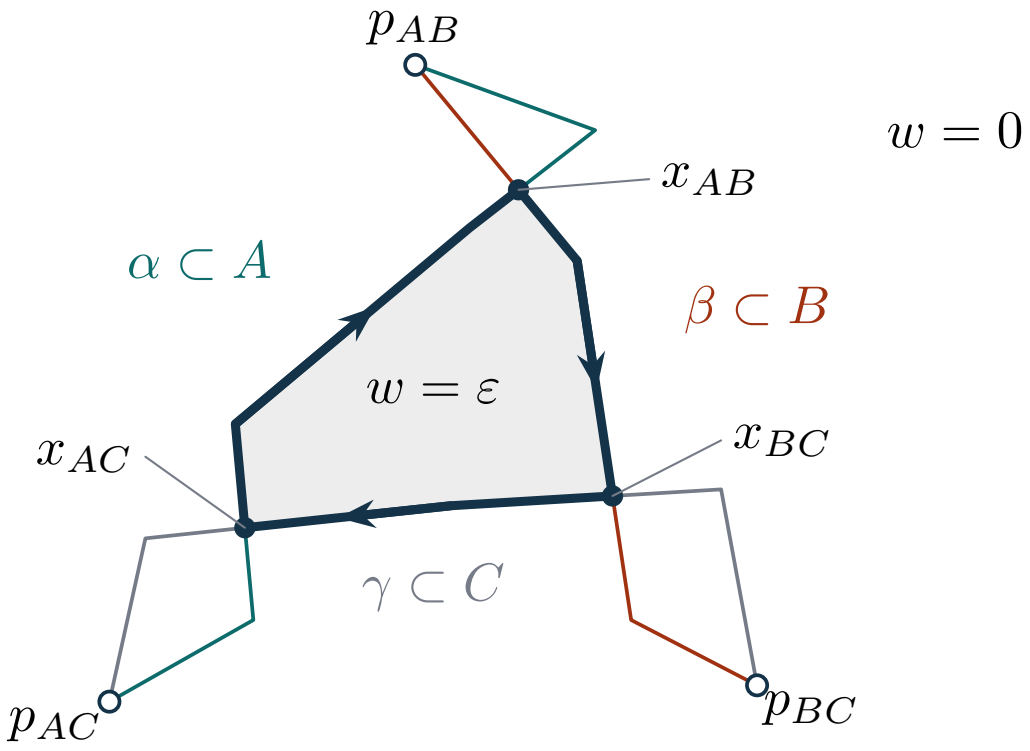

Only~\ref{it:01or0-1} needs an argument. Choose points $p_{AB}\in A\cap B$, $p_{AC}\in A\cap C$, $p_{BC}\in B\cap C$ and simple paths $\alpha\subset A$ from $p_{AB}$ to $p_{AC}$, $\beta\subset B$ from $p_{AB}$ to $p_{BC}$, and $\gamma\subset C$ from $p_{AC}$ to $p_{BC}$ (Figure~\ref{fig:winding}). Let $x_{AC}$ be the first point of $\alpha$ on $\gamma$, let $x_{AB}$ be the last point of $\alpha$ on $\beta$ before $x_{AC}$, and let $x_{BC}$ be the first point of $\beta$ on $\gamma$ after $x_{AB}$. Since $A\cap B\cap C=\emptyset$, these three points are distinct, and by their choice the arcs of $\alpha$, $\beta$, $\gamma$ between them meet only at their endpoints. So the three arcs form a Jordan curve in $A\cup B\cup C$, which passes from $A$ to $B$ at $x_{AB}$, from $B$ to $C$ at $x_{BC}$, and from $C$ to $A$ at $x_{AC}$, and therefore represents the loop of $(A,B,C)$. Its winding number is $\pm1$ around the points of its interior, with a sign given by its orientation, and $0$ around all other points.

We call a triple $ABC$ \emph{hollow} if $A\cap B\cap C=\emptyset$, the sign in~\ref{it:01or0-1} its \emph{sign}, and the set of points $y$ with $w(ABC;y)\neq0$ its \emph{hole}. In these terms the $(4,3)$ property says that among the four triples of any four members of $\cF$, at most three are hollow.
\smallskip

Note that the $k$-simplices of the barycentric subdivision $\sd(X)$ are the flags $(F_0\subsetneq F_1\subsetneq \dots \subsetneq F_k)$ of product cells. For each triangle $\tau=(F_0\subsetneq F_1\subsetneq F_2)$ and $j\in\{1,2,3,4\}$, define
\[
t_j(\tau) = w(l_{F_0}l_{F_1}l_{F_2};y)\quad (y \in \pi_j(F_2)),
\]
which is independent of the choice of $y$ since $\pi_j(F_2)$ is connected and disjoint from $l_{F_0}\cup l_{F_1} \cup l_{F_2}$. In words, $t_j(\tau)$ records whether the $j$-th point lies in the hole of the three members missed near $\tau$. By~\ref{it:winding-cocycle}, each $t_j$ is an integral $2$-cocycle on $\sd(X)$.

Let $\eta \in H^2(S^2;\bZ)$ be the generator dual to the oriented plane $\bR^2 \subset S^2$, and write $u_j = \pi_j^*\eta \in H^2(X;\bZ)$. We claim that $[t_j]=u_j$.
Since $H^2(X;\bZ)=\bigoplus_{j=1}^4 \bZ u_j$, it is enough to show $t_j(S_k)=\delta_{jk}$, where $S_k$ is the coordinate sphere on which every coordinate other than the $k$-th equals $\infty$ and $\delta$ is the Kronecker delta.
On $S_k$ with $k\neq j$, we have $\pi_j\equiv \infty$, hence $t_j=0$.

On $S_j\cong S^2$, the number $t_j(S_j)$ turns out to count fixed points. Let $z:S_j\to\Omega$ be a continuous map sending each vertex $F$ of $\sd(S_j)$ to the base point of $l_F$ and each edge $(F_0\subsetneq F_1)$ along the fixed path from $l_{F_0}$ to $l_{F_1}$; it exists since $\Omega$ is contractible. On the edge $(F_0\subsetneq F_1)$, which lies in $F_1$, the map $z$ takes values in $l_{F_0}\cup l_{F_1}$, which misses $F_1$. Hence $z$ has no fixed point on the edges, and on the boundary of a triangle $\tau=(F_0\subsetneq F_1\subsetneq F_2)$ it traces the loop of $(l_{F_0},l_{F_1},l_{F_2})$, which stays outside $F_2\supseteq\tau$. Therefore the number of fixed points of $z$ in $\tau$, counted with sign, is the winding number of this loop around any point of $\tau$, that is, $\pm t_j(\tau)$ with the sign comparing the order of the flag with the orientation of $S^2$. (If $\infty\in F_2$, both numbers are zero.) Summing over $\tau$, we see that $t_j(S_j)$ is the number of fixed points of $z$ counted with sign, namely the degree of the map $y\mapsto y-z(y)$ of $S^2$. As $z$ is bounded, this map fixes $\infty$ and is homotopic to the identity, so $t_j(S_j)=1$.

\subsection{Holes, parity, and signs}\label{sec:signs}

Fix a cell $F$. For labels $A,B,C\in\Lambda(F)$, put $t_j(ABC)=w(ABC;y)$ for $y\in\pi_j(F)$, so that $t_j(\tau)=t_j(l_{F_0}l_{F_1}l_{F_2})$ for every triangle $\tau=(F_0\subsetneq F_1\subsetneq F_2)$ with $F_2\subseteq F$. Each $t_j$ is an alternating $2$-cocycle on $\Lambda(F)$ by~\ref{it:winding-local} and~\ref{it:winding-cocycle}. We say that \emph{$p_j$ lies in the hole of $ABC$} if $t_j(ABC)\neq0$; by~\ref{it:01or0-1}, $t_j(ABC)$ is then the sign of $ABC$, the same for all $j$. Let
\[
h(ABC)=\bigl(t_1(ABC)+t_2(ABC)+t_3(ABC)\bigr) \bmod 2,
\]
and call $ABC$ \emph{odd} or \emph{even} accordingly. Odd triples are hollow by~\ref{it:winding-zero}. As $h$ is a cocycle modulo $2$, four labels contain an even number of odd triples, hence none or exactly two by the $(4,3)$ property.

\smallskip
\noindent\textbf{Signed lifts.}
A \emph{lift} of $h$ on $L\subseteq\Lambda(F)$ is an alternating integral $2$-cocycle $s$ on $L$ with values in $\{0,\pm1\}$ such that $s\equiv h \pmod 2$.

\begin{figure}[htbp]
\centering
\begin{tikzpicture}[font=\small,line join=round]
  \begin{scope}
    \draw[ink,line width=1.2pt,fill=black!7,rounded corners=9pt] (90:1.3)--(210:1.3)--(330:1.3)--cycle;
    \fill[ink] (-0.3,-0.18) circle (1.7pt) node[above] {$p_i$};
    \fill[ink] (0.3,-0.18) circle (1.7pt) node[above] {$p_j$};
    \fill[ink] (1.75,0.55) circle (1.7pt) node[right] {$p_k$};
    \node at (-1.25,0.55) {sign $\sigma$};
    \node at (0,-1.15) {$s=\sigma(\eps_i+\eps_j)\in\{0,\pm2\}$};
    \node at (0,-1.75) {(a)};
  \end{scope}
  \begin{scope}[xshift=7.4cm,yshift=-.15cm]
    \node[circle,draw=ink,line width=.8pt,inner sep=1.5pt] (e1) at (-1.3,.75) {$\eps_1$};
    \node[circle,draw=ink,line width=.8pt,inner sep=1.5pt] (e2) at (1.3,.75) {$\eps_2$};
    \node[circle,draw=ink,line width=.8pt,inner sep=1.5pt] (e3) at (0,-.95) {$\eps_3$};
    \draw[rust,line width=1pt] (e1)--(e2);
    \draw[rust,line width=1pt] (e1)--(e3);
    \draw[rust,line width=1pt] (e2)--(e3);
    \node[rust] at (0,1.2) {$\eps_1=-\eps_2$ on $Z_\Delta$};
    \node[rust,left] at (-.85,-.25) {$\eps_1=-\eps_3$ on $Z_2$};
    \node[rust,right] at (.85,-.25) {$\eps_2=-\eps_3$ on $Z_1$};
    \node at (0,-1.6) {(b)};
  \end{scope}
\end{tikzpicture}
\setlength{\abovecaptionskip}{6pt}
\smallfigurecaption
\caption{(a) A hole containing exactly two of the first three points forces their signs to be opposite. (b) The three constraints cannot hold together; in Section~\ref{sec:contradiction}, each is enforced on one subcomplex of $X$: on $Z_1=\{p_1=\infty\}$, on $Z_2=\{p_2=\infty\}$, and on the diagonal $Z_\Delta=\{p_1=p_2\}$.}
\label{fig:frustration}
\end{figure}
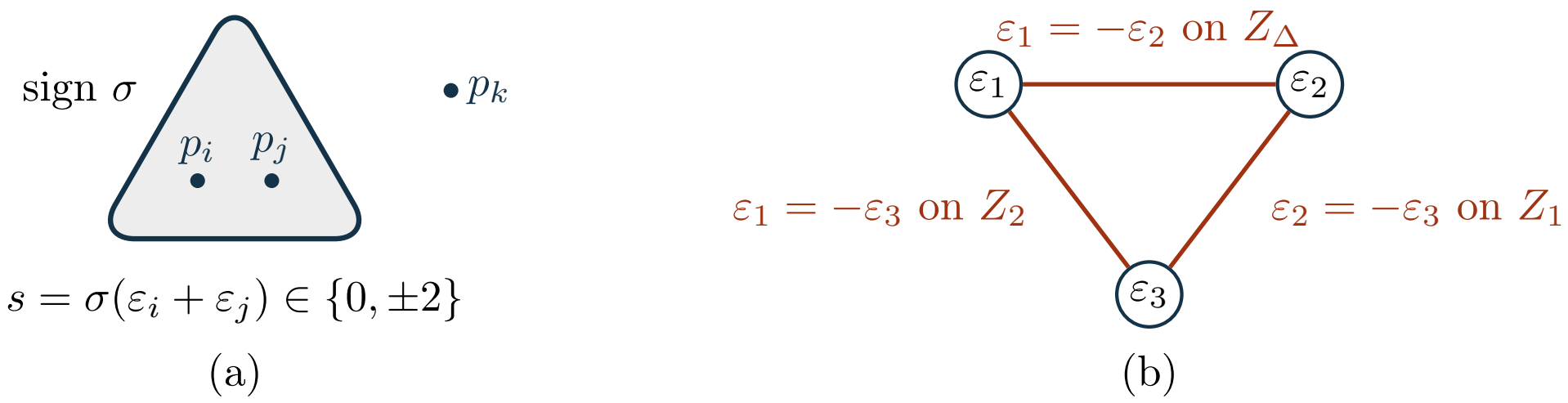

Consider $s=\eps_1t_1+\eps_2t_2+\eps_3t_3$ with $\eps_1,\eps_2,\eps_3\in\{\pm1\}$ not all equal, so that $\eps_1+\eps_2+\eps_3=\pm1$ and $s\equiv h\pmod 2$. On a hollow triple of sign $\sigma$, this $s$ takes the value $\sigma\sum\eps_i$, summed over the points $p_i$ in the hole. This is $\pm1$ if the hole contains one or all three of $p_1,p_2,p_3$; if it contains exactly two of them, $p_i$ and $p_j$, it is $0$ or $\pm2$ according to whether $\eps_i=-\eps_j$ or not (Figure~\ref{fig:frustration}(a)). Therefore, for $\eps_1,\eps_2,\eps_3\in\{\pm1\}$ not all equal:
\begin{equation}\label{eq:star}
\begin{minipage}{.86\linewidth}
    \emph{$\eps_1t_1+\eps_2t_2+\eps_3t_3$ is a lift of $h$ on $L$ if and only if $\eps_i=-\eps_j$ for every pair $\{i,j\}$ such that the hole of some triple in $L$ contains $p_i$ and $p_j$ but not the third point.}
\end{minipage}
\end{equation}
In particular, we have lifts of this form in three situations (Figure~\ref{fig:frustration}(b)):
\begin{itemize}
    \item if $p_1=\infty$ throughout $F$, then $t_1=0$ and $t_2-t_3$ is a lift on $\Lambda(F)$;
    \item if $p_2=\infty$ throughout $F$, then $t_2=0$ and $t_1-t_3$ is a lift on $\Lambda(F)$;
    \item if $\pi_1(F)=\pi_2(F)$, then $t_1=t_2$ and $t_1-t_2+t_3=t_3$ is a lift on $\Lambda(F)$.
\end{itemize}

In general no lift exists on all of $\Lambda(F)$, but the $(4,3)$ property always provides lifts on at most five labels.

\begin{lemma}\label{lem:lift}
    Let $L\subseteq\Lambda(F)$ and $r\in L$, and let $G_r$ be the graph on $L$ in which $AB$ is an edge if $h(rAB)=1$.
    \begin{enumerate}[label=\textup{(\alph*)}]
        \item\label{it:lift-graph} For all $A,B,C\in L$, $h(ABC)$ is the parity of the number of edges among $A,B,C$. The graph $G_r$ contains no triangle and no induced matching of size two.
        \item\label{it:lift-bip} $h$ has a lift on $L$ if and only if $G_r$ is bipartite, and then the lift is unique up to sign. In particular, $h$ has a lift on $L$ if $|L|\leq5$.
        \item\label{it:lift-c5} If $h$ has no lift on $L$, then $L$ is partitioned into six nonempty classes $\kappa_*\ni r$ and $\kappa_0,\dots,\kappa_4$ such that $AB$ is an edge exactly when $A\in\kappa_i$ and $B\in\kappa_{i\pm1}$ for some $i\in\bZ_5$. Two labels are in the same class if and only if they are \emph{twins} in $L$, that is, $h(ABC)=0$ for all $C\in L$. Moreover, if $L\subseteq L'\subseteq\Lambda(F)$, then $\kappa'\mapsto\kappa'\cap L$ is a bijection from the classes of $L'$ to the classes of $L$.
    \end{enumerate}
\end{lemma}

\begin{proof}
    \ref{it:lift-graph} The first statement is the cocycle condition $h(ABC)=h(rBC)+h(rAC)+h(rAB)$. A triangle $ABC$ would make all four triples of $rABC$ odd, and an induced matching $\{AB,CD\}$ all four triples of $ABCD$, which is impossible.

    \ref{it:lift-bip} A cocycle $s$ on $L$ is determined by the alternating function $c(AB)=s(rAB)$ through $s(ABC)=c(AB)+c(BC)+c(CA)$, and every alternating $c$ vanishing on pairs containing $r$ arises. For $s$ to be a lift, $c$ must be $\pm1$ on edges of $G_r$ and $0$ on non-edges. We view such a $c$ as an orientation of $G_r$, with $A\to B$ if $c(AB)=1$. By~\ref{it:lift-graph}, three labels span at most two edges, and the conditions on $s(ABC)$ hold automatically unless they span a path $A-B-C$, where $s(ABC)$ must vanish, meaning that $B$ is a source or a sink. Hence the lifts correspond to the orientations of $G_r$ in which every vertex is a source or a sink. Since by~\ref{it:lift-graph} at most one component of $G_r$ has edges, such an orientation exists if and only if $G_r$ is bipartite, and it is then unique up to reversing all edges. If $|L|\leq5$, then $G_r$ has at most four non-isolated vertices and no triangle, so it is bipartite.

    \ref{it:lift-c5} A shortest odd cycle of $G_r$ is induced, and by~\ref{it:lift-graph} it has length five; let its vertices be $0,\dots,4$ in cyclic order. By~\ref{it:lift-graph}, the neighbors on this cycle of any other vertex are either none or $j-1$ and $j+1$ for a unique $j$: they are pairwise non-adjacent, and a single neighbor $j$ would give an induced matching with $(j+2)(j+3)$. Let $\kappa_j$ consist of $j$ and the vertices with neighbors $j\pm1$ on the cycle, and $\kappa_*$ of all remaining vertices. Three more applications of~\ref{it:lift-graph} show that the vertices in $\kappa_*$ are isolated, that there are no edges inside $\kappa_j$ or between $\kappa_j$ and $\kappa_{j+2}$, and that $\kappa_j$ is completely joined to $\kappa_{j+1}$. By~\ref{it:lift-graph}, two labels are twins if and only if they are non-adjacent and have the same neighbors, which now means that they lie in the same class. Finally, twins in $L'$ are twins in $L$, and representatives of the six classes of $L$ are pairwise not twins in $L'$, which gives the bijection.
\end{proof}

A set of six labels on which $h$ has no lift is called an \emph{exceptional sextet}. By Lemma~\ref{lem:lift}\ref{it:lift-c5}, for each of its labels $r$ the graph $G_r$ is a $5$-cycle on the other five (Figure~\ref{fig:roles}(a)). Call a triple \emph{paired} if its hole contains exactly two of the points $p_1,p_2,p_3$.

\begin{lemma}\label{lem:pairs}
    Let $L\subseteq\Lambda(F)$ be a set on which $h$ has no lift. Then for each pair $\{i,j\}\subset\{1,2,3\}$, some triple in $L$ has $p_i$ and $p_j$ but not the third point in its hole. If $L$ is an exceptional sextet, then moreover every label of $L$ belongs to a paired triple in $L$.
\end{lemma}

\begin{proof}
    If, say, the pair $\{1,2\}$ did not occur, then $t_1+t_2-t_3$ would be a lift on $L$ by~\eqref{eq:star}.

    Let $L$ be an exceptional sextet. By Lemma~\ref{lem:lift}, its odd triples are the ten triples $r\,j\,(j{+}1)$ and $j\,(j{+}1)\,(j{+}3)$ with $j\in\bZ_5$. Each lies in three of the fifteen quadruples of $L$, and a quadruple contains at most two odd triples, so every quadruple contains exactly two. Paired triples are even and hollow. Hence two paired triples cannot share two labels, as their union would be four labels with four hollow triples. Consequently three paired triples, one for each pair $\{i,j\}$, cover at least $9-3=6$ labels.
\end{proof}

\noindent\textbf{The square.}
Recall the cup product of simplicial cochains $(f \cupp g)(v_0, \dots, v_{k+m}) = f(v_0,\dots,v_k)\,g(v_k,\dots,v_{k+m})$, which satisfies $\delta(f \cupp g) = \delta f \cupp g + (-1)^k f \cupp \delta g$. For a $4$-simplex $(F_0\subsetneq\dots\subsetneq F_4)$ of $\sd(X)$, let $s$ be a lift of $h$ on $\{l_{F_0},\dots,l_{F_4}\}\subseteq\Lambda(F_4)$, which exists and is unique up to sign by Lemma~\ref{lem:lift}\ref{it:lift-bip}, and define
\[
q(F_0,\dots,F_4)=s(l_{F_0}l_{F_1}l_{F_2})\,s(l_{F_2}l_{F_3}l_{F_4}).
\]
The sign ambiguity disappears in the product, so $q$ is a well-defined integral $4$-cochain on $\sd(X)$. If $s$ is a lift on $\Lambda(F)$, then $q=s\cupp s$ on all simplices $(F_0\subsetneq\dots\subsetneq F_4)$ with $F_4\subseteq F$.

Call a cell $F$ \emph{active} if $h$ has no lift on $\Lambda(F)$. Cells containing an active cell are active, since $\Lambda$ is monotone and lifts restrict. If the six labels of a $5$-simplex $(F_0\subsetneq\dots\subsetneq F_5)$ have a common lift $s$, then $q=s\cupp s$ on its faces and $\delta q$ vanishes on it. Therefore
\begin{equation}\label{eq:deltaq}
    \delta q(F_0,\dots,F_5)\neq0 \quad\Longrightarrow\quad \text{$l_{F_0},\dots,l_{F_5}$ form an exceptional sextet, and $F_5$ is active.}
\end{equation}

\subsection{The contradiction}\label{sec:contradiction}

To cancel $\delta q$ on active cells, we modify $t_4$ as follows.

\begin{lemma}\label{lem:correction}
    There is a rational $2$-cocycle $t_4'$ on $\sd(X)$ such that for every triangle $(F_0\subsetneq F_1\subsetneq F_2)$,
    \[
    t_4'(F_0,F_1,F_2)=t_4(F_0,F_1,F_2) \text{ if $F_2$ is not active,}\quad\text{and}\quad t_4'(F_0,F_1,F_2)=0 \text{ if $F_0$ is active.}
    \]
\end{lemma}

We prove Lemma~\ref{lem:correction} in Section~\ref{sec:correction} and first complete the proof of Theorem~\ref{thm:upper_reduction}.

\begin{proof}[Proof of Theorem~\ref{thm:upper_reduction}]
    Let $Q=q\cupp t_4'$, a rational $6$-cochain on $\sd(X)$. For a $7$-simplex $(F_0\subsetneq\dots\subsetneq F_7)$,
    \[
    \delta Q(F_0,\dots,F_7)=\delta q(F_0,\dots,F_5)\,t_4'(F_5,F_6,F_7)=0,
    \]
    because by~\eqref{eq:deltaq} the first factor vanishes unless $F_5$ is active, in which case the second vanishes. So $Q$ is a cocycle. In the cohomology ring $H^*(X;\bQ)=\bQ[u_1,u_2,u_3,u_4]/(u_1^2,u_2^2,u_3^2,u_4^2)$ we can write
    \begin{equation}\label{eq:Qclass}
    [Q]=\alpha_1\,u_2u_3u_4+\alpha_2\,u_1u_3u_4+\alpha_3\,u_1u_2u_4+\alpha_4\,u_1u_2u_3 \qquad(\alpha_i\in\bQ).
    \end{equation}
    Suppose that $Z$ is a subcomplex of $\sd(X)$ and $s=\eps_1t_1+\eps_2t_2+\eps_3t_3$, with integers $\eps_i$, is a lift on $\Lambda(F)$ for every cell $F$ in $Z$. Then $Z$ contains no active cell, so $q=s\cupp s$ and $t_4'=t_4$ on $Z$, and since $[t_j]=u_j$,
    \begin{equation}\label{eq:QonZ}
    [Q]\big|_Z=(\eps_1u_1+\eps_2u_2+\eps_3u_3)^2\,u_4\big|_Z.
    \end{equation}
    By the three cases listed after~\eqref{eq:star}, this applies to $Z_1=\{p_1=\infty\}$ with $s=t_2-t_3$, to $Z_2=\{p_2=\infty\}$ with $s=t_1-t_3$, and to the diagonal $Z_\Delta=\{p_1=p_2\}$ with $s=t_1-t_2+t_3$. Here $Z_\Delta$ is the subcomplex of $\sd(X)$ spanned by the barycenters of the cells $\sigma\times\sigma\times\tau\times\nu$; it is the image of the diagonal embedding $d:(S^2)^3\to X$, $d(x,y,z)=(x,x,y,z)$.

    On $Z_1$ we have $u_1=0$, so~\eqref{eq:Qclass} and~\eqref{eq:QonZ} give $\alpha_1u_2u_3u_4=(u_2-u_3)^2u_4=-2u_2u_3u_4$, and $\alpha_1=-2$. In the same way, $Z_2$ gives $\alpha_2=-2$. Let $a,b,c$ be the generators of $H^2((S^2)^3;\bQ)$ coming from the three factors, so that $d^*u_1=d^*u_2=a$, $d^*u_3=b$, and $d^*u_4=c$. Then~\eqref{eq:Qclass} gives
    \[
    d^*[Q]=(\alpha_1+\alpha_2)\,abc+\alpha_3\,a^2c+\alpha_4\,a^2b=-4\,abc\neq0,
    \]
    whereas~\eqref{eq:QonZ} gives $d^*[Q]=(a-a+b)^2c=b^2c=0$. This contradiction proves Theorem~\ref{thm:upper_reduction}.
\end{proof}

\subsection{Proof of Lemma~\ref{lem:correction}}\label{sec:correction}

By Lemma~\ref{lem:lift}\ref{it:lift-c5}, the labels of an active cell $F$ fall into six classes of twins. The key point is that twins leave no hole for the fourth point.

\begin{lemma}\label{lem:role}
    Let $F$ be an active cell. If $a,b,c\in\Lambda(F)$ are twins in $\Lambda(F)$, then $t_4(abc)=0$.
\end{lemma}

\begin{proof}
    Suppose that $t_4(abc)\neq0$. Call a triple of labels \emph{$4$-hollow} if $p_4$ lies in its hole; so $abc$ is $4$-hollow. Odd triples and $4$-hollow triples are hollow, and four labels never have four hollow triples. Apply Lemma~\ref{lem:lift}\ref{it:lift-c5} with $r=a$; then $a,b,c\in\kappa_*$, and we choose labels $0,\dots,4$ with $j\in\kappa_j$. For $x\in\{a,b,c\}$ and $j\in\bZ_5$, the triples $x\,j\,(j{+}1)$ and $j\,(j{+}1)\,(j{+}3)$ are odd, and all other triples in $\{x,0,\dots,4\}$ are even.

    \smallskip
    \noindent\textup{(1)} \emph{For each $j$, exactly one pair $xy\subset\{a,b,c\}$ makes $xyj$ $4$-hollow, and consecutive $j$ have different pairs.}
    By~\ref{it:winding-cocycle} for $t_4$ on $abcj$, the number of such pairs is odd. If $xyj$ and $xy(j{+}1)$ were both $4$-hollow, then with the odd triples $x\,j\,(j{+}1)$ and $y\,j\,(j{+}1)$ all four triples of $xyj(j{+}1)$ would be hollow. So consecutive $j$ share no pair, and no $j$ has all three pairs.

    \smallskip
    Thus the pairs form a proper $3$-coloring of the $5$-cycle, and after renaming we may assume that they are $bc,ca,bc,ca,ab$ for $j=0,\dots,4$ (Figure~\ref{fig:roles}(b)). Let $o_j$ be the element of $\{a,b,c\}$ not in the pair of $j$, so $(o_0,\dots,o_4)=(a,b,a,b,c)$.

    \smallskip
    \noindent\textup{(2)} \emph{$a14$ and $b24$ are $4$-hollow, and $b14$ and $a24$ are intersecting.}
    Let $jk$ be a diagonal of the pentagon with $o_j\neq o_k$, and let $W_{jk}$ be the set of $x\in\{a,b,c\}$ such that $xjk$ is $4$-hollow. By~\ref{it:winding-cocycle} for $t_4$ on $xyjk$, the triples $xjk$ and $yjk$ are both or neither $4$-hollow if and only if the same holds for $xyj$ and $xyk$, that is, if and only if $\{x,y\}=\{o_j,o_k\}$. Hence $W_{jk}$ is $\{o_j,o_k\}$ or its complement. So $W_{14}$ is $\{b,c\}$ or $\{a\}$, and $W_{24}$ is $\{a,c\}$ or $\{b\}$. They are disjoint, since $x12$ and $124$ are odd, and $x14$, $x24$ cannot both be hollow in addition. Therefore $W_{14}=\{a\}$ and $W_{24}=\{b\}$. Now $b12$, $124$, $b24$ are hollow, so $b14$ is intersecting, and $a12$, $124$, $a14$ are hollow, so $a24$ is intersecting.

    \smallskip
    \noindent\textup{(3)} \emph{The label $4$ belongs to no paired triple of $E=\{c,0,1,2,3,4\}$.} This contradicts Lemma~\ref{lem:pairs}, since $E$ has one label in each class and is therefore an exceptional sextet.
    The even triples of $E$ containing $4$ are $234$, $340$, $401$, $c14$, and $c24$. We show that the first three are intersecting and that $t_1,t_2,t_3$ vanish on the last two. In $b234$, the triples $b23$, $b34$ are odd and $b24$ is $4$-hollow by (2), so $234$ is intersecting. In $a401$, the triples $a40$, $a01$ are odd and $a14$ is $4$-hollow, so $401$ is intersecting. For $340$, take $x\in W_{30}\neq\emptyset$: the triples $x34$, $x40$ are odd and $x30$ is $4$-hollow. Next, $bc0$ is $4$-hollow. In $bc01$ the triples $b01$, $c01$ are odd, so $bc1$ is intersecting; in $bc04$ the triples $b04$, $c04$ are odd, so $bc4$ is intersecting. Together with $b14$ from (2), three triples of $bc14$ are intersecting, so~\ref{it:winding-cocycle} gives $t_i(c14)=0$ for $i=1,2,3$. Symmetrically, $ac3$ is $4$-hollow, so $ac2$ and $ac4$ are intersecting by $ac23$ and $ac34$; with $a24$ from (2),~\ref{it:winding-cocycle} on $ac24$ gives $t_i(c24)=0$ for $i=1,2,3$.
\end{proof}\vspace{-0.5em}

\begin{figure}[htbp]
\centering
\begin{tikzpicture}[font=\small,line join=round,y=.88cm]
  \begin{scope}
    \foreach \i in {0,...,4}{\coordinate (A\i) at ({126-72*\i}:1.2);}
    \fill[teal,opacity=.2] (0,0)--(A0)--(A1)--cycle;
    \fill[rust,opacity=.2] (A2)--(A3)--(A0)--cycle;
    \draw[slate,line width=1pt] (A0)--(A1)--(A2)--(A3)--(A4)--cycle;
    \foreach \i in {0,...,4}{
      \fill[ink] (A\i) circle (2pt);
      \node at ({126-72*\i}:1.52) {$\i$};
    }
    \fill[ink] (0,0) circle (2pt) node[below=1pt] {$r$};
    \node at (0,-2.3) {(a)};
  \end{scope}
  \begin{scope}[xshift=6.2cm]
    \foreach \i in {0,...,4}{\coordinate (B\i) at ({126-72*\i}:1.2);}
    \draw[slate,line width=1pt] (B0)--(B1)--(B2)--(B3)--(B4)--cycle;
    \draw[slate,densely dashed] (B1)--(B4) node[pos=.4,above=-1pt,text=ink] {$a$};
    \draw[slate,densely dashed] (B2)--(B4) node[pos=.4,below=-1pt,text=ink] {$b$};
    \foreach \i/\lab/\col in {0/bc/teal,1/ca/rust,2/bc/teal,3/ca/rust,4/ab/ink}{
      \node[fill=white,inner sep=2pt,text=\col,font=\small\bfseries] at (B\i) {$\lab$};
      \node[text=slate] at ({126-72*\i}:1.78) {$\i$};
    }
    \node at (0,-2.3) {(b)};
  \end{scope}
\end{tikzpicture}
\smallfigurecaption
\caption{(a) An exceptional sextet: for each label $r$, the graph $G_r$ is a $5$-cycle on the other five. The odd triples are $r$ with an edge (such as $r01$) and an edge with the opposite vertex (such as $230$). (b) In the proof of Lemma~\ref{lem:role}, the vertex $j$ carries the pair $xy$ of twins for which $p_4$ lies in the hole of $xyj$; the dashed diagonals $14$ and $24$ carry the unique twin $x$ for which $p_4$ lies in the hole of $x14$ and $x24$, respectively.}
\label{fig:roles}
\end{figure}
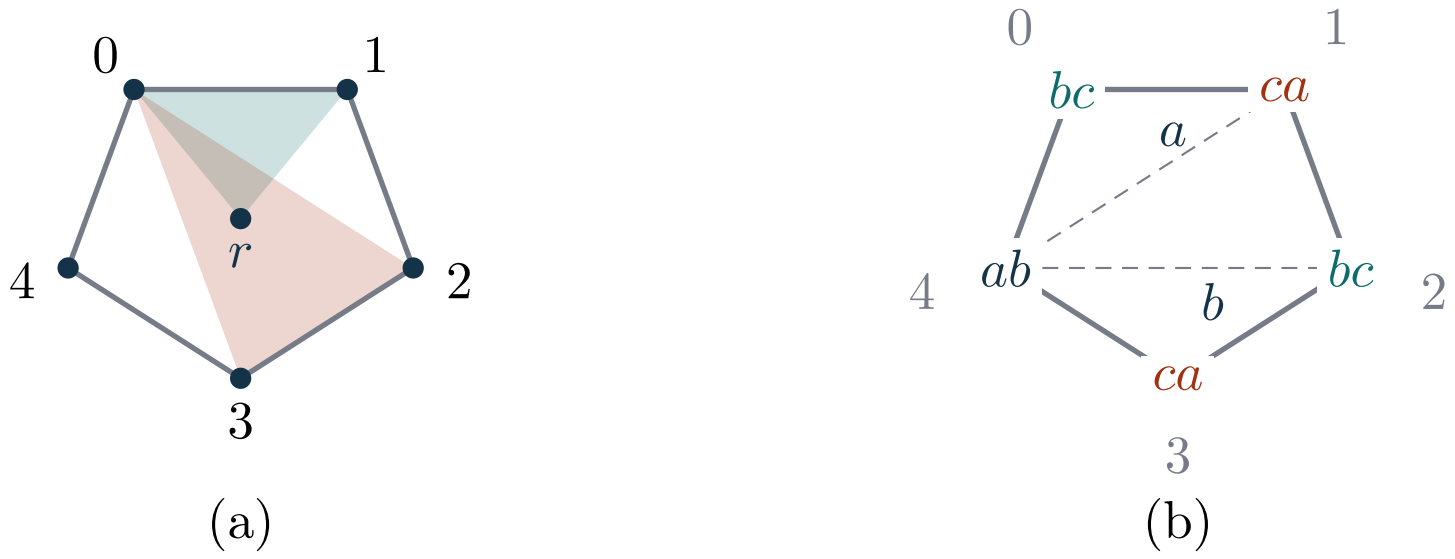\vspace{-0.5em}

\begin{proof}[Proof of Lemma~\ref{lem:correction}]
    For each active cell $F$ and each class $\kappa$ of $\Lambda(F)$, fix a representative $\rho(F,\kappa)\in\kappa$. Let $(F_0\subsetneq F_1\subsetneq F_2)$ be a triangle of $\sd(X)$. If $F_2$ is not active, put $t_4'(F_0,F_1,F_2)=t_4(F_0,F_1,F_2)$. If $F_2$ is active, then for each class $\kappa$ of $\Lambda(F_2)$ and $i\in\{0,1,2\}$ let $\lambda_\kappa(F_i)=\rho(F_i,\kappa\cap\Lambda(F_i))$ if $F_i$ is active, where $\kappa\cap\Lambda(F_i)$ is a class of $\Lambda(F_i)$ by Lemma~\ref{lem:lift}\ref{it:lift-c5}, and $\lambda_\kappa(F_i)=l_{F_i}$ otherwise; and put
    \[
    t_4'(F_0,F_1,F_2)=\frac16\sum_{\kappa}w\bigl(\lambda_\kappa(F_0)\lambda_\kappa(F_1)\lambda_\kappa(F_2);y\bigr)\qquad(y\in\pi_4(F_2)),
    \]
    which is well defined because all labels involved lie in $\Lambda(F_2)$. If $F_0$ is active, then so are $F_1$ and $F_2$, the three labels $\lambda_\kappa(F_i)$ lie in $\kappa$ and are twins in $\Lambda(F_2)$, and every term vanishes by Lemma~\ref{lem:role}.

    It remains to check that $\delta t_4'=0$ on a $3$-simplex $(F_0\subsetneq\dots\subsetneq F_3)$. If $F_3$ is not active, then neither are the other cells, and $t_4'=t_4$ on all four faces. Let $F_3$ be active. The three faces containing $F_3$ are averages over the classes $\kappa$ of $\Lambda(F_3)$. So is the face $(F_0,F_1,F_2)$: if $F_2$ is not active, all its terms equal $t_4(F_0,F_1,F_2)$, and if $F_2$ is active, its classes are the sets $\kappa\cap\Lambda(F_2)$ by Lemma~\ref{lem:lift}\ref{it:lift-c5}, which give the same labels $\lambda_\kappa(F_i)$. Hence $\delta t_4'(F_0,\dots,F_3)$ is the average over $\kappa$ of the left-hand side of~\ref{it:winding-cocycle} for the four labels $\lambda_\kappa(F_0),\dots,\lambda_\kappa(F_3)$ and a point $y\in\pi_4(F_3)$, and therefore vanishes.
\end{proof}

\section{The lower bound}\label{sec:lower}

The first example was found by a computer search; we then extracted its structure and built a simpler, symmetric one. We first present the symmetric example, fifteen polygons with the $(4,3)$ property that cannot be pierced by three points, and then briefly describe the original example and how it was found.

\subsection{A construction with fifteen polygons}

Let $Y_0,\dots,Y_4$ be the vertices of a unit regular pentagon centered at the origin $O$ in counterclockwise order (reading indices modulo $5$), and put $X_i = 2Y_i$ for each $i\in \bZ_5$. For each $i\in\bZ_5$, define convex polygons $A_i,B_i,C_i$, fifteen in total, by
\begin{align*}
    A_i &= \conv(X_{i-1}, Y_{i-1},X_i,X_{i+1}),\\
    B_i &= \conv(X_{i-1},Y_{i-1},X_i,Y_{i+1}),\\
    C_i &= \conv(X_{i-1},Y_{i+1},-Y_{i-1}).
\end{align*}

\begin{figure}[htbp]
\centering
\begin{minipage}[b]{0.46\linewidth}
\centering
\begin{tikzpicture}[x=1.22cm,y=1.22cm,font=\scriptsize,line join=round]
  \path[use as bounding box] (-1.3,-2.4) rectangle (2.5,2.3);
  \foreach \i in {0,...,4} {
    \coordinate (Y\i) at ({72*\i}:1);
    \coordinate (X\i) at ({72*\i}:2);
    \coordinate (mY\i) at ({72*\i+180}:1);
  }
  \coordinate (O) at (0,0);
  \coordinate (Z4) at (intersection of Y4--X1 and X3--Y0);
  \coordinate (Z0) at (intersection of X4--Y1 and Y0--X2);
  \coordinate (Z1) at (intersection of X0--Y2 and Y1--X3);
  \draw[slate!40,densely dashed] (0,0)--(X0) (0,0)--(X1) (0,0)--(X4) (0,0)--(mY4);
  \fill[ink!70,fill opacity=0.22] (Y4)--(X4)--(X0)--(X1)--cycle;
  \fill[teal!85,fill opacity=0.26] (Y4)--(X4)--(X0)--(Y1)--cycle;
  \fill[rust!85,fill opacity=0.26] (mY4)--(X4)--(Y1)--cycle;
  \draw[ink,line width=1.15pt] (Y4)--(X4)--(X0)--(X1)--cycle;
  \draw[rust,line width=1.0pt] (mY4)--(X4)--(Y1)--cycle;
  \draw[teal,line width=0.95pt,densely dashed] (Y4)--(X4)--(X0)--(Y1)--cycle;
  \foreach \p in {X4,Y4,X0,Y0,X1,Y1,mY4,Z4,Z0,Z1} \fill[ink] (\p) circle (1.35pt);
  \fill[ink] (O) circle (1.1pt);
  \node[ink,font=\small\bfseries] at (0.9,1) {$A_0$};
  \node[rust!90!black,font=\small\bfseries] at (0.1,0.5) {$C_0$};
  \node[teal!85!black,font=\small\bfseries] at (1,-0.3) {$B_0$};
  \node[below right,inner sep=1.5pt] at (X4) {$X_4$};
  \node[below left,inner sep=1.5pt] at (Y4) {$Y_4$};
  \node[right,inner sep=2pt] at (X0) {$X_0$};
  \node[above right,inner sep=1.5pt] at (X1) {$X_1$};
  \node[above,inner sep=1.5pt] at (Y1) {$Y_1$};
  \node[above left,inner sep=1.2pt] at (mY4) {$-Y_4$};
  \node[left,inner sep=1.5pt] at (O) {$O$};
  \node[above right,inner sep=1.5pt] at (Y0) {$Y_0$};
  \node[below right,inner sep=1.2pt] at (Z4) {$Z_4$};
  \node[above right,inner sep=1.2pt] at (Z0) {$Z_0$};
  \node[left,inner sep=2pt] at (Z1) {$Z_1$};
\end{tikzpicture}
\par\smallskip{\small (a) $A_0$, $B_0$, and $C_0$}
\end{minipage}\hfill
\begin{minipage}[b]{0.50\linewidth}
\centering
\begin{tikzpicture}[x=1.22cm,y=1.22cm,font=\scriptsize,line join=round]
  \path[use as bounding box] (-2.1,-2.4) rectangle (2.5,2.3);
  \foreach \i in {0,...,4} {
    \coordinate (Y\i) at ({72*\i}:1);
    \coordinate (X\i) at ({72*\i}:2);
    \coordinate (mY\i) at ({72*\i+180}:1);
  }
  \coordinate (O) at (0,0);
  \foreach \i in {0,...,4} {
    \pgfmathtruncatemacro{\nx}{mod(\i+1,5)}
    \draw[slate!45,densely dashed] (O)--(X\i);
    \draw[slate!65] (Y\i)--(Y\nx);
  }
  \draw[rust,thick] (Y0)--(X2);
  \draw[teal,thick] (X4)--(Y1);
  \coordinate (B0) at (36:2.2);
  \draw[slate!50,densely dotted] (O)--(B0);
  \coordinate (Z0) at (intersection of O--B0 and X4--Y1);
  \draw[ink!65,densely dotted] (X4)--(mY4);
  \foreach \i in {0,...,4} {
    \fill[ink] (X\i) circle (1.35pt) (Y\i) circle (1.35pt);
  }
  \fill[ink] (Z0) circle (1.45pt);
  \fill[ink] (O) circle (1.25pt) node[below left,inner sep=1.2pt] {$O$}
    (mY4) circle (1.35pt) node[above left,inner sep=1.2pt] {$-Y_4$};
  \node[right,inner sep=2pt] at (X0) {$X_0$};
  \node[above right,inner sep=1.5pt] at (X1) {$X_1$};
  \node[above left,inner sep=1.5pt] at (X2) {$X_2$};
  \node[below left,inner sep=1.5pt] at (X3) {$X_3$};
  \node[below right,inner sep=1.5pt] at (X4) {$X_4$};
  \node[above right,inner sep=1.5pt] at (Y0) {$Y_0$};
  \node[above left,inner sep=1.5pt] at (Y1) {$Y_1$};
  \node[below left,inner sep=1.5pt] at (Y4) {$Y_4$};
  \node[right,xshift=2pt,yshift=1.5pt,inner sep=0.8pt] at (Z0) {$Z_0$};
\end{tikzpicture}
\par\smallskip{\small (b) Regular pentagons and crossing segments}
\end{minipage}
\caption{Fifteen-polygon construction from $Y_i$ and $X_i = 2Y_i$.}
\label{fig:pentagon_lower}
\end{figure}
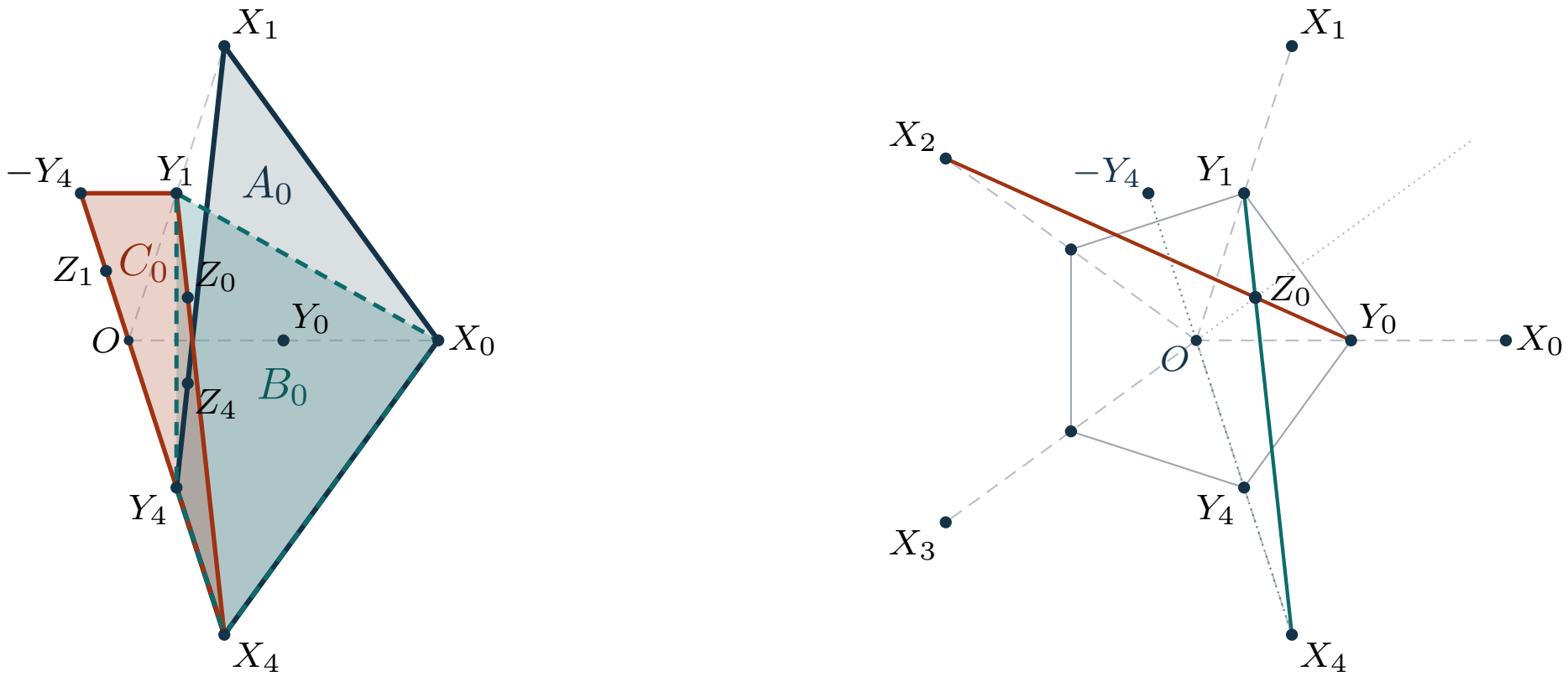

Call the ray $OX_i$ \emph{ray $i$}, and let $Z_i$ be the intersection of the segment $[X_{i-1},Y_{i+1}]$ and the angle bisector between ray $i$ and ray $i+1$ (Figure~\ref{fig:pentagon_lower}).

\begin{proposition}\label{prop:lower43}
    The fifteen polygons $\{A_i,B_i,C_i\}_{i\in\bZ_5}$ have the $(4,3)$ property.
\end{proposition}

\begin{proof}
    Write $T_j=\{X_j,Y_j,Z_j\}$ and say that $A_i,B_i,C_i$ have \emph{index} $i$. By symmetry, $Z_i$ also lies on the segment $[Y_i,X_{i+2}]$. Hence, as Figure~\ref{fig:pentagon_lower}(a) shows, the polygons of index $i$ contain the following points of $T_{i-1}$, $T_i$, and $T_{i+1}$.
    \begin{equation}\label{eq:incidence}
    \begin{array}{c|ccc}
         & T_{i-1} & T_i & T_{i+1}\\\hline
        A_i & X_{i-1},\,Y_{i-1},\,Z_{i-1} & X_i,\,Y_i & X_{i+1}\\
        B_i & X_{i-1},\,Y_{i-1},\,Z_{i-1} & X_i,\,Y_i,\,Z_i & Y_{i+1}\\
        C_i & X_{i-1},\,Y_{i-1},\,Z_{i-1} & Z_i & Y_{i+1},\,Z_{i+1}
    \end{array}
    \end{equation}
    In particular, every polygon of index $i$ contains $T_{i-1}$ and meets both $T_i$ and $T_{i+1}$.

    Suppose that some four polygons have no three with a common point. If two of them have the same index, say $1$, then both contain $T_0$, so the other two have indices in $\{2,3\}$. Thus there are four possible cases for the indices (up to symmetry): $1234$, $1123$, $1122$, and $1133$. The last two are impossible, since the two polygons of index $2$ ($3$, respectively) would force the other two to have indices in $\{3,4\}$ ($\{4,0\}$, respectively).

    Now if three of the polygons, say $F,G,H$, have indices $i-1,i,i+1$, then $T_i\subseteq H$, so $F$ and $G$ have no common point in $T_i$, which by~\eqref{eq:incidence} forces $G=C_i$ and $F\neq C_{i-1}$. In the case $1234$, applying this to the indices $123$ shows that the polygon of index $2$ is $C_2$, and applying it to $234$ shows that it is not. In the case $1123$, this shows that the polygon of index $2$ is $C_2$ and the two polygons of index $1$ are $A_1$ and $B_1$, but $X_1\in A_1\cap B_1\cap C_2$ by~\eqref{eq:incidence}. In either case we have a contradiction.
\end{proof}

\begin{proposition}\label{prop:lowertau4}
    The fifteen polygons $\{A_i,B_i,C_i\}_{i\in\bZ_5}$ cannot be pierced by three points.
\end{proposition}

\begin{proof}
    For $j\in\bZ_5$, let $S_j$ be the sector between ray $j$ and ray $j+1$, including ray $j$ but excluding ray $j+1$ and $O$, so that $S_0,\dots,S_4$ partition $\bR^2\setminus\{O\}$. As Figure~\ref{fig:pentagon_lower} shows, $A_i$ and $B_i$ lie in the convex wedge between ray $i-1$ and ray $i+1$, miss $O$, and meet ray $i+1$ only at $X_{i+1}$ and $Y_{i+1}$, respectively, while $C_i$ lies in the closed half-plane bounded by the line $OX_{i-1}$ that contains $X_i$. Hence a point of $S_j$ lies only in polygons of index $j-1$, $j$, or $j+1$, and it lies in $A_{j-1}$ ($B_{j-1}$, respectively) only if it is $X_j$ ($Y_j$, respectively).

    \noindent\begin{minipage}{\linewidth}
    \setlength{\parindent}{\normalparindent}
    \setlength{\intextsep}{3pt}
    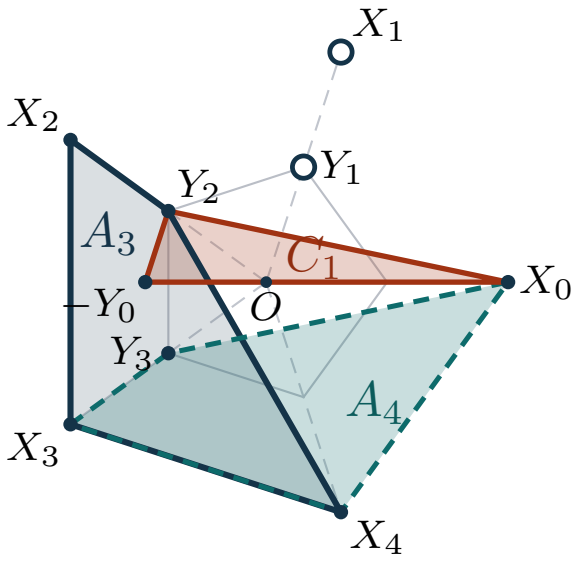
\begin{wrapfigure}{r}{.3\linewidth}
        \centering
        \setlength{\captionindent}{0pt}
        \setlength{\abovecaptionskip}{4pt}
\begin{tikzpicture}[x=0.8cm,y=0.8cm,font=\scriptsize,line join=round,
    every node/.append style={scale=.94}]
  \path[use as bounding box] (-2.2,-2.3) rectangle (2.6,2.2);
  \foreach \i in {0,...,4} {
    \coordinate (Y\i) at ({72*\i}:1);
    \coordinate (X\i) at ({72*\i}:2);
    \coordinate (mY\i) at ({72*\i+180}:1);
  }
  \coordinate (O) at (0,0);
  \foreach \i in {0,...,4} {
    \pgfmathtruncatemacro{\nx}{mod(\i+1,5)}
    \draw[slate!40,densely dashed] (O)--(X\i);
    \draw[slate!45] (Y\i)--(Y\nx);
  }
  \fill[ink!70,fill opacity=0.22] (Y2)--(X2)--(X3)--(X4)--cycle;
  \fill[teal!85,fill opacity=0.26] (Y3)--(X3)--(X4)--(X0)--cycle;
  \fill[rust!85,fill opacity=0.26] (mY0)--(X0)--(Y2)--cycle;
  \draw[ink,line width=1.15pt] (Y2)--(X2)--(X3)--(X4)--cycle;
  \draw[teal,line width=0.95pt,densely dashed] (Y3)--(X3)--(X4)--(X0)--cycle;
  \draw[rust,line width=1.0pt] (mY0)--(X0)--(Y2)--cycle;
  \foreach \p in {X0,X2,X3,X4,Y2,Y3,mY0} \fill[ink] (\p) circle (1.35pt);
  \fill[ink] (O) circle (1.1pt);
  \foreach \p in {X1,Y1} \draw[ink,fill=white,line width=0.9pt] (\p) circle (2.1pt);
  \node[ink,font=\small\bfseries] at (-1.3,0.4) {$A_3$};
  \node[teal!85!black,font=\small\bfseries] at (0.9,-1) {$A_4$};
  \node[rust!90!black,font=\small\bfseries] at (0.4,0.2) {$C_1$};
  \node[right,inner sep=2pt] at (X0) {$X_0$};
  \node[above right,inner sep=2pt] at (X1) {$X_1$};
  \node[above left,inner sep=1.5pt] at (X2) {$X_2$};
  \node[below left,inner sep=1.5pt] at (X3) {$X_3$};
  \node[below right,inner sep=1.5pt] at (X4) {$X_4$};
  \node[right,inner sep=3pt] at (Y1) {$Y_1$};
  \node[above right,inner sep=1.5pt] at (Y2) {$Y_2$};
  \node[left,inner sep=2.5pt] at (Y3) {$Y_3$};
  \node[below left,inner sep=1.2pt] at (mY0) {$-Y_0$};
  \node[below,inner sep=2pt] at (O) {$O$};
\end{tikzpicture}
        \makeatletter\def\@captionfont{\normalfont\footnotesize}\makeatother
        \caption{$A_3$, $A_4$, and $C_1$ have no common point.}
        \label{fig:pentagon4}
    \end{wrapfigure}

    Suppose that three points $p,q,r$ pierce all fifteen polygons, and say that a point in $S_j$ \emph{serves} the indices $j$ and $j+1$. If an index $i$, say $0$, is not served by the three points, then $A_0$ and $B_0$ can only be pierced by $X_1$ and $Y_1$, so these are two of the three points. However, $A_3$, $A_4$, and $C_1$ avoid $X_1$ and $Y_1$ and have no common point (Figure~\ref{fig:pentagon4}).

    Now suppose every index is served. By symmetry, we may assume $p \in S_0$, $q \in S_1$, and $r \in S_3$. Then $A_3$, $C_3$, and at least one of $A_4$ and $B_4$ are missed by $p$ and $q$, but neither $A_3, C_3, A_4$ nor $A_3, C_3, B_4$ has a common point (Figure~\ref{fig:pentagon5}).\qedhere
    \end{minipage}
\end{proof}

\begin{figure}[htbp]
\centering
\newcommand{\pentagonfiveshapes}{%
  \foreach \i in {0,...,4} {
    \coordinate (Y\i) at ({72*\i}:1);
    \coordinate (X\i) at ({72*\i}:2);
    \coordinate (mY\i) at ({72*\i+180}:1);
  }
  \coordinate (O) at (0,0);
  \fill[slate!13] (O)--(0:2.2) arc[start angle=0,end angle=144,radius=2.2]--cycle;
  \foreach \i in {0,...,4} {
    \pgfmathtruncatemacro{\nx}{mod(\i+1,5)}
    \draw[slate!40,densely dashed] (O)--(X\i);
    \draw[slate!45] (Y\i)--(Y\nx);
  }
  \fill[ink!70,fill opacity=0.22] (Y2)--(X2)--(X3)--(X4)--cycle;
  \fill[teal!85,fill opacity=0.2] (Y3)--(X3)--(X4)--(X0)--cycle;
  \fill[violet!60,fill opacity=0.2] (Y3)--(X3)--(X4)--(Y0)--cycle;
  \fill[rust!85,fill opacity=0.3] (mY2)--(X2)--(Y4)--cycle;
  \draw[ink,line width=1.15pt] (Y2)--(X2)--(X3)--(X4)--cycle;
  \draw[teal,line width=0.95pt,densely dashed] (Y3)--(X3)--(X4)--(X0)--cycle;
  \draw[violet!75!black,line width=0.95pt,dash pattern=on 1pt off 1.6pt] (Y3)--(X3)--(X4)--(Y0)--cycle;
  \draw[rust,line width=1.0pt] (mY2)--(X2)--(Y4)--cycle;
  \foreach \p in {X2,X3,X4,Y2,Y3,Y4,mY2} \fill[ink] (\p) circle (1.35pt);
  \fill[ink] (O) circle (1.1pt);
  \foreach \p in {X0,Y0} \draw[ink,fill=white,line width=0.9pt] (\p) circle (2.1pt);
}
\begin{minipage}[b]{0.48\linewidth}
\centering
\begin{tikzpicture}[x=1.22cm,y=1.22cm,scale=.93,transform shape,font=\scriptsize,line join=round]
  \path[use as bounding box] (-2.1,-2.3) rectangle (2.5,2.2);
  \pentagonfiveshapes
  \draw[ink,line width=0.5pt] (-0.45,-0.52) rectangle (-0.05,-0.2);
  \node[ink,font=\small\bfseries] at (-1.3,0.3) {$A_3$};
  \node[teal!85!black,font=\small\bfseries] at (1.1,-0.9) {$A_4$};
  \node[violet!75!black,font=\small\bfseries] at (0.6,-1.3) {$B_4$};
  \node[rust!90!black,font=\small\bfseries] at (0.4,-0.6) {$C_3$};
  \node[slate!80!black,font=\small] at (36:1.6) {$S_0$};
  \node[slate!80!black,font=\small] at (108:1.6) {$S_1$};
  \node[slate!80!black,font=\small] at (252:1.9) {$S_3$};
  \node[right,inner sep=3pt] at (X0) {$X_0$};
  \node[above,inner sep=3pt] at (Y0) {$Y_0$};
  \node[above left,inner sep=1.5pt] at (X2) {$X_2$};
  \node[below left,inner sep=1.5pt] at (X3) {$X_3$};
  \node[below right,inner sep=1.5pt] at (X4) {$X_4$};
  \node[above right,inner sep=1.5pt] at (Y2) {$Y_2$};
  \node[left,inner sep=2.5pt] at (Y3) {$Y_3$};
  \node[below,xshift=-2pt,inner sep=2.5pt] at (Y4) {$Y_4$};
  \node[right,inner sep=2pt] at (mY2) {$-Y_2$};
  \node[above right,inner sep=1.5pt] at (O) {$O$};
\end{tikzpicture}
\par\smallskip{\small (a) $A_3$, $C_3$, $A_4$, and $B_4$}
\end{minipage}\hfill
\begin{minipage}[b]{0.48\linewidth}
\centering
\begin{tikzpicture}[x=14cm,y=14cm,scale=.93,transform shape,font=\scriptsize,line join=round]
  \path[use as bounding box] (-0.45,-0.52) rectangle (-0.05,-0.2);
  \begin{scope}
    \clip (-0.45,-0.52) rectangle (-0.05,-0.2);
    \pentagonfiveshapes
  \end{scope}
  \draw[ink,line width=0.5pt] (-0.45,-0.52) rectangle (-0.05,-0.2);
  \node[ink,font=\small\bfseries] at (-0.4,-0.38) {$A_3$};
  \node[rust!90!black,font=\small\bfseries] at (-0.15,-0.27) {$C_3$};
  \node[violet!75!black,font=\small\bfseries] at (-0.09,-0.4) {$B_4$};
  \node[teal!85!black,font=\small\bfseries] at (-0.08,-0.49) {$A_4$};
\end{tikzpicture}
\par\medskip{\small (b) Enlarged view of the box in (a)}
\end{minipage}
\caption{$A_3$ and $C_3$ miss $S_0\cup S_1$ (shaded), while $A_4$ and $B_4$ miss $S_1$ and meet $S_0$ only at $X_0$ and $Y_0$, respectively. Neither $A_3, C_3, A_4$ nor $A_3, C_3, B_4$ has a common point.}
\label{fig:pentagon5}
\end{figure}

\subsection{A construction with eleven polygons}

Giving up the symmetry, eleven polygons suffice. For $i\in\bZ_5$, let $x_i,y_i,z_i$ be the following points.
\[
\begin{array}{c|ccccc}
    i & 0 & 1 & 2 & 3 & 4\\\hline
    x_i & (-10,-13) & (17,-13) & (18,8) & (-5,10) & (-14,3)\\
    y_i & (-1,-9) & (14,-11) & (7,3) & (-5,9) & (-6,-1)\\
    z_i & (2,-5) & (5,-1) & (2,2) & (-2,2) & (-4,-2)
\end{array}
\]
Let $A_i'$, $B_i'$, and $C_i'$ be the convex hulls of the points listed in the corresponding rows of~\eqref{eq:incidence}, with $X,Y,Z$ replaced by $x,y,z$. Then the eleven polygons $A_i'$, $C_i'$ ($i\in\bZ_5$) and $B_0'$ have the $(4,3)$ property and cannot be pierced by three points. We omit the verification.

\begin{remark}
    The eleven polygons were found first, by computer search, and the fifteen polygons were extracted from them afterwards. Instead of searching over polygons, we searched over abstract simplicial complexes that could be nerves of pairwise intersecting planar convex families with the $(4,3)$ property and no cover by three faces: such a nerve is determined by its triangles by Helly's theorem and is $2$-collapsible~\cite{Wegner1975,Tancer2013}. A SAT solver produced a candidate complex on ten vertices. Placing one point for each maximal face and taking each polygon to be the convex hull of the points of the faces containing it realizes all required intersections, so it remained to move these points to remove the unwanted ones. Local optimization left ten polygons with a single unwanted triple intersection, which can be pierced by three points, but only by taking one point in each of three specific convex regions. An eleventh polygon avoiding these three regions and preserving the $(4,3)$ property was then found by enumerating the directions of three separating lines. Finally, we shrank the polygons to convex hulls of fifteen integer points, which exposed the cyclic incidence pattern~\eqref{eq:incidence}, and symmetrizing $B_0'$ gave the fifteen polygons.

    Similar searches, together with explicit constructions, give the following lower bounds on $\HD(p,q)$ for other small parameters, where the previous bound is $p-q+1$ in each case. We do not include the constructions here.
    \[
    \begin{array}{c|cccccc}
        p & 5 & 6 & 7 & 8 & 9 & 10\\\hline
        \HD(p,3)\geq & 6 & 8 & 11 & 13 & 17 & 21\\
        \HD(p,4)\geq & & & 5 & 6 & 7 & 9
    \end{array}
    \]
\end{remark}

\section{Weaker upper bounds}\label{sec:weaker_upper}

Before obtaining four, we had the upper bounds $8$, $6$, and $5$, sharing the same idea.
We choose a line $\ell$ and two regions $P_R$ and $P_B$ on its two sides, and split the members meeting $\ell$ into two classes so that two members of the same class whose intersections with $\ell$ are disjoint meet on the side of their class (Lemma~\ref{lem:side}). We then pierce each class using a bounded number of points.

Elementary arguments give four points for each class, yielding $8$. Choosing one point in the region of each class by a Helly-type theorem for planar sets, proved via planar homology, leaves two points on $\ell$ for each class, giving $6$. Choosing three points on $\ell$ and a point in each region simultaneously via Brouwer's fixed-point theorem reduces the bound to $5$.

\subsection{Common setup}\label{sec:setup}

Let $\cF$ be a family with the $(4,3)$ property and $|\cF| \geq 4$. We define a line $\ell$, compact convex polygons $P_R$ and $P_B$, and a pairwise intersecting subfamily $\cG \subseteq \cF$ in two cases.

First suppose that $\cF$ is pairwise intersecting. By the following standard sweeping argument (see, e.g., Wegner~\cite{Wegner1975}), we may assume that some two members intersect in a single point.
Choose a generic direction $v$ and let $r \in \bR$ be the minimum number such that
\[
F_1 \cap F_2 \cap H_r \neq \emptyset \quad\text{where}\quad H_r=\{x \in \bR^2: v\cdot x \leq r\}
\]
for all $F_1, F_2 \in \cF$. Replacing each $F \in \cF$ by $F \cap H_r$ does not change the intersection pattern, and afterwards $R \cap B = \{p\}$ for some $R, B \in \cF$ and a point $p$ on the boundary of $H_r$.
We may assume that neither $R$ nor $B$ is a singleton; otherwise $p$ pierces $\cF$. The tangent cones of $R$ and $B$ at $p$ are convex cones in a half-plane which meet only at their apex, so there is a line $\ell$ through $p$ such that $R\setminus\{p\}$ and $B\setminus\{p\}$ lie strictly on opposite sides of $\ell$. Let $\cG=\cF$, and let $P_R$ and $P_B$ be the parts of $\hull{\bigcup\cF}$ in the closed half-planes of $\ell$ containing $R$ and $B$, respectively.

Now suppose that $\cF$ has a disjoint pair. Let $C, \cG, \cL, K$ be as in Observation~\ref{obs:star}, fix $L_0 \in \cL$ and a line $\ell$ strictly separating $C$ from $L_0$, and let $R=P_R=C$ and $B=P_B=K$.

In both cases, we call the open half-plane bounded by $\ell$ and containing $R\setminus\ell$ the \emph{red side}, and the opposite one the \emph{blue side}.
The family $\cG$ is pairwise intersecting and each of its members meets $P_R$ and $P_B$, hence $\ell$. Any point of $P_R$ together with any point of $P_B$ pierces $\cF \setminus \cG$. For $G \in \cG$, we call $G \cap \ell$ the \emph{trace} of $G$. Note that if $G_1$ and $G_2$ have disjoint traces, then their intersection lies strictly on the red side or strictly on the blue side.

\begin{observation}\label{obs:oneside}
    Let $\cT\subseteq\cG$ be a nonempty subfamily with pairwise disjoint traces. If any two members of $\cT$ intersect on the red side, then $P_R\cap\bigcap\cT\neq\emptyset$. If any two members of $\cT$ intersect on the blue side, then $P_B\cap\bigcap\cT\neq\emptyset$.
\end{observation}

\begin{proof}
    A single member of $\cG$ meets $P_R$ and $P_B$, so let $|\cT|\geq2$, and suppose that the members of $\cT$ pairwise intersect on the red side. In the pairwise intersecting case, these intersections miss $B$; so $B\notin\cT$, and Observation~\ref{obs:pairwise_intersecting} with $Z=B$ gives a common point of $\cT$, which lies on the red side and hence in $P_R$. In the other case, all pairwise intersections of $\cT\cup\{C\}$ miss $L_0$, and Observation~\ref{obs:pairwise_intersecting} with $Z=L_0$ gives a common point of $\cT$ in $C$. The blue statement is proved in the same way, except that in the second case the pairwise intersections of $\cT$ miss $C$, and the last statement of Observation~\ref{obs:star} gives a common point of $\cT$ in $K$.
\end{proof}

Consider the $2$-edge-colored graph on $\cG$ whose edges are the trace-disjoint pairs, where the edge $G_1G_2$ is red if their intersection lies on the red side, and blue if it lies on the blue side.

\begin{observation}\label{obs:noalt}
    The graph defined above contains no alternating $4$-cycle, that is, no $4$-cycle whose edges are alternately red and blue.
\end{observation}

\begin{proof}
    Any three vertices of such a cycle span a red and a blue edge, so the corresponding three sets have no common point. This contradicts the $(4,3)$ property.
\end{proof}

\begin{lemma}\label{lem:interval}
    Let $G$ be the disjointness graph of a finite family of intervals on a line (that is, two intervals are adjacent if and only if they are disjoint), with edges colored red and blue. If $G$ contains no alternating $4$-cycle, then its vertices can be partitioned into two parts $V_R$ and $V_B$ such that all edges of $G[V_R]$ are red and all edges of $G[V_B]$ are blue.
\end{lemma}

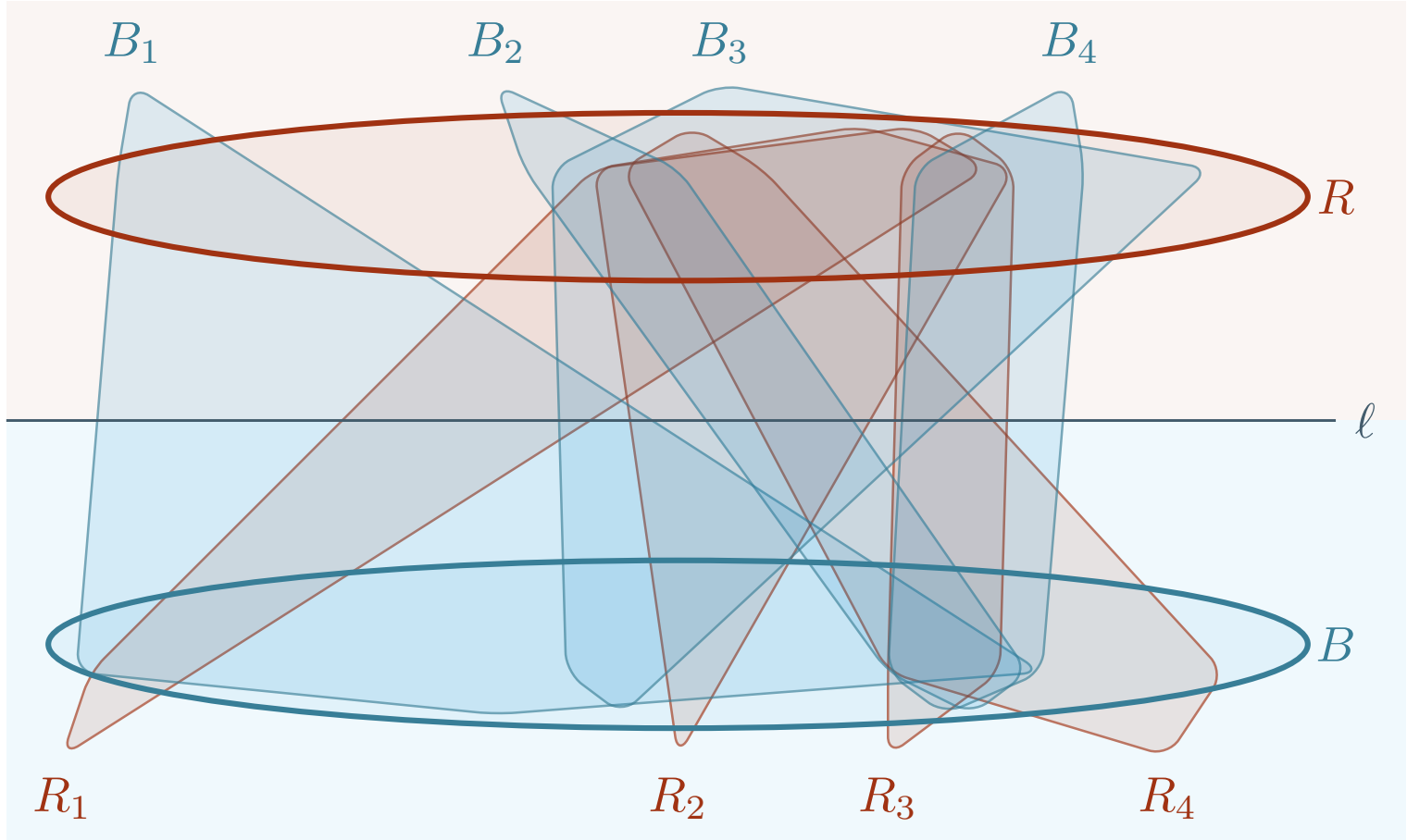
\begin{figure}[htbp]
\centering
\begin{tikzpicture}[font=\small,line join=round,
    member/.style={rounded corners=4pt,line width=.48pt,draw opacity=.66,fill opacity=.115},
    red member/.style={member,draw=rust,fill=rust},
    blue member/.style={member,draw=cyan!52!black,fill=cyan!65!blue}]
  \fill[rust!5] (0,0) rectangle (10,3);
  \fill[cyan!5] (0,0) rectangle (10,-3);
  \fill[rust,opacity=.06] (4.8,1.6) ellipse [x radius=4.5,y radius=.6];
  \fill[cyan!65!blue,opacity=.06] (4.8,-1.6) ellipse [x radius=4.5,y radius=.6];

  \path[red member] (0.4,-2.4) -- (7,1.8) -- (6.5,2.1) -- (4.2,1.8) -- (0.6,-1.8) -- cycle;
  \path[red member] (4.2,1.8) -- (4.8,-2.4) -- (7.2,1.8) -- (6.1,2.1) -- cycle;
  \path[red member] (6.3,-1.8) -- (6.3,-2.4) -- (7.1,-1.8) -- (7.2,1.8) -- (6.8,2.1) -- (6.4,1.8) -- cycle;
  \path[red member] (4.4,1.8) -- (6.3,-1.8) -- (8.3,-2.4) -- (8.7,-1.8) -- (5.4,1.8) -- (4.9,2.1) -- cycle;
  \path[blue member] (0.5,-1.8) -- (3.5,-2.1) -- (7.4,-1.8) -- (0.9,2.4) -- (0.8,1.8) -- cycle;
  \path[blue member] (3.5,2.4) -- (3.7,1.8) -- (6.3,-1.8) -- (6.9,-2.1) -- (7.3,-1.8) -- (4.8,1.8) -- cycle;
  \path[blue member] (3.9,1.8) -- (4,-1.8) -- (4.4,-2.1) -- (8.6,1.8) -- (5.1,2.4) -- cycle;
  \path[blue member] (6.3,-1.8) -- (6.7,-2.1) -- (7.4,-1.8) -- (7.7,1.8) -- (7.6,2.4) -- (6.5,1.8) -- cycle;
  \draw[rust,line width=1.15pt] (4.8,1.6) ellipse [x radius=4.5,y radius=.6];
  \draw[cyan!52!black,line width=1.15pt] (4.8,-1.6) ellipse [x radius=4.5,y radius=.6];
  \draw[ink!80,line width=.55pt] (0,0) -- (9.5,0) node[right] {$\ell$};
  \node[rust] at (9.5,1.6) {$R$};
  \node[cyan!52!black] at (9.5,-1.6) {$B$};
  \foreach \i/\x in {1/0.4,2/4.8,3/6.3,4/8.3}
    \node[rust] at (\x,-2.7) {$R_{\i}$};
  \foreach \i/\x in {1/0.9,2/3.5,3/5.1,4/7.6}
    \node[cyan!52!black] at (\x,2.7) {$B_{\i}$};
\end{tikzpicture}
\smallfigurecaption
\caption{In this example of Lemma~\ref{lem:side}, $R_1,R_2,R_3$ have
pairwise disjoint traces and meet above $\ell$. Likewise, $B_1,B_2,B_4$
have pairwise disjoint traces and meet below $\ell$. The traces of $R_3,R_4$ overlap, yet
$R_3\cap R_4\cap R=\emptyset$. Similarly, $B_2,B_3$ have overlapping
traces and $B_2\cap B_3\cap B=\emptyset$.}
\label{fig:side}
\end{figure}

The proof of Lemma~\ref{lem:interval} is elementary but technical, and we give it in Appendix~\ref{app:interval}. By Observation~\ref{obs:noalt}, it applies to the traces of the members of $\cG$. Combined with Observation~\ref{obs:oneside}, it gives the following partition of $\cG$, which we fix for the rest of this section (Figure~\ref{fig:side}).

\begin{lemma}\label{lem:side}
    There is a partition $\cG=\cG_R\sqcup \cG_B$ such that any two members of $\cG_R$ ($\cG_B$, respectively) with disjoint traces intersect on the red side (blue side, respectively). Consequently, every nonempty subfamily of $\cG_R$ ($\cG_B$, respectively) with pairwise disjoint traces has a common point in $P_R$ ($P_B$, respectively).
\end{lemma}

\subsection{Eight points via elementary convexity}\label{sec:eight}

We use the following $2$-interval theorem of Gy\'arf\'as and Lehel.

\begin{theorem}[{\cite[Theorem~2]{GL1970}}]\label{lem:2interval}
    Let $\ell_1$ and $\ell_2$ be two lines, and for each $i$ in a finite set $\cA$ let $I_i\subset\ell_1$ be a segment and $J_i\subset\ell_2$ a possibly empty segment. If for all $i,j\in\cA$ the segments $I_i$ and $I_j$ intersect or the segments $J_i$ and $J_j$ intersect, then the family $\{I_i\cup J_i\}_{i \in \cA}$ is pierced by two points, one on $\ell_1$ and one on $\ell_2$.
\end{theorem}

\begin{lemma}\label{lem:4points1side}
    Let $\cH$ be a pairwise intersecting family and let $\ell$ be a line. If every subfamily of $\cH$ with pairwise disjoint traces on $\ell$ has a common point, then $\tau(\cH) \leq 4$.
\end{lemma}

\begin{figure}[htbp]
\centering
\begin{tikzpicture}[font=\small, line join=round,
    region/.style={line width=.8pt,fill opacity=.12}]
  \draw[region,draw=rust,fill=rust]
    (0.3,0) -- (1.7,0) -- (5,3.4) -- (3.5,3.4) -- cycle;
  \draw[region,draw=ink,fill=ink]
    (5,0) -- (6.4,0) -- (4.4,3.4) -- (3,3.4) -- cycle;
  \draw[region,draw=orange!80!black,fill=orange]
    (1.2,0) -- (5.4,0) -- (5.1,1) -- (1.7,1) -- cycle;
  \node[rust] at (2.4,1.6) {$A$};
  \node[orange!75!black] at (3,0.5) {$B$};
  \node[ink] at (5,1.6) {$C$};

  \draw[ink] (-0.1,0) -- (10.7,0) node[right] {$\ell$};
  \foreach \a/\b/\S in {7.1/8.5/F,9/10.4/G}{
    \draw[slate,line width=2.3pt] (\a,0) -- (\b,0)
      node[midway,below=3pt] {$\S\cap\ell$};
  }
  \fill[ink] (1.7,0.3) circle (1.6pt) node[above,inner sep=2pt] {$q$};
  \fill[ink] (6.4,0) circle (1.6pt) node[below=3pt] {$p=r(C)$};
  \draw[teal,dashed] (0.2,1.9) -- (10.7,1.9) node[right] {$\ell'$};

  \draw[teal,line width=1.4pt] (3.4,0.7) -- (4,3);
  \foreach \x/\y in {3.4/0.7,4/3}
    \fill[teal] (\x,\y) circle (1.8pt);
  \draw[slate,thin] (4.1,3) -- (5.7,3.1)
    node[right,ink] {$A\cap C\cap F\cap G$};
  \draw[slate,thin] (3.5,0.7) -- (6,0.8)
    node[right,ink] {$B\cap F\cap G$};
\end{tikzpicture}
\setlength{\abovecaptionskip}{8pt}
\caption{In Lemma~\ref{lem:4points1side}, the line $\ell'$ separates
$A\cap C$ from $B$. The marked points belong to $F\cap G$, so the
segment joining them meets $\ell'$ in $F\cap G$.}
\label{fig:4points1side}
\end{figure}
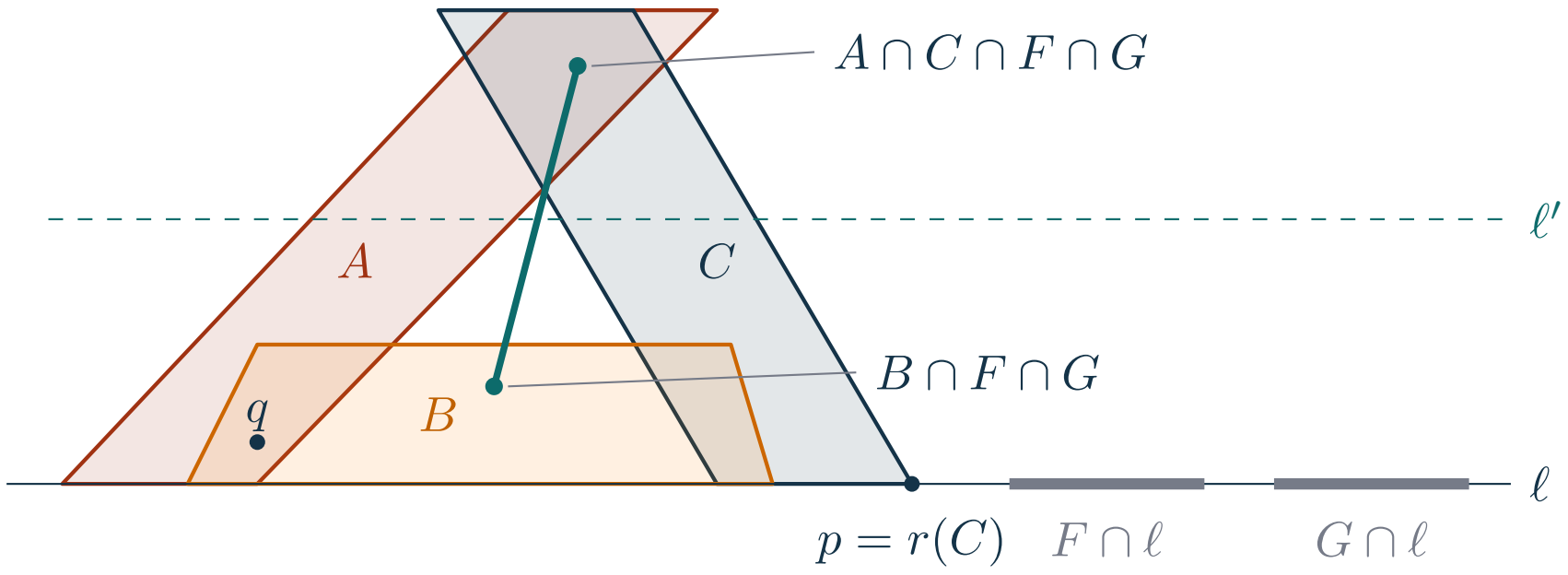

\begin{proof}
    We may assume that $\cH$ has no common point. Orient $\ell$ from left to right, and let $r(H)$ be the right endpoint of the trace $H \cap \ell$, with $r(H)=-\infty$ if the trace is empty.
    Let $p\in\ell$ be the leftmost point such that the members $H$ with $r(H)\leq p$ have no common point. By the choice of $p$, the members with $r(H)<p$ have a common point $q$. The points $p$ and $q$ pierce every member except possibly those with nonempty trace lying strictly to the right of $p$. Let $\cH'$ be the family of these remaining members.

    By Helly's theorem, there are $A, B, C \in \cH$ with $r(A), r(B), r(C)\leq p$ and $A\cap B\cap C=\emptyset$. Their traces have no common point, so by Helly's theorem on the line two of the traces are disjoint, say those of $A$ and $C$. Let $\ell'$ be a line separating $A\cap C$ from $B$.

    Let $F, G \in \cH'$ have disjoint traces. Then $A,C,F,G$ have pairwise disjoint traces, so they have a common point; in particular, $F\cap G$ meets $A\cap C$. Similarly, $B, F, G$ have pairwise disjoint traces, so $F\cap G$ meets $B$. Thus the convex set $F\cap G$ meets $\ell'$ (Figure~\ref{fig:4points1side}). Hence any two members of $\cH'$ intersect on $\ell$ or on $\ell'$, and by Theorem~\ref{lem:2interval}, $\cH'$ can be pierced by two points.
\end{proof}

\begin{proof}[Proof of $\HD(4,3)\leq8$]
    In the pairwise intersecting case, $\cG=\cF$, and by Lemma~\ref{lem:side} we can apply Lemma~\ref{lem:4points1side} to $\cG_R$ and to $\cG_B$. This gives four points for each class, hence eight in all.

    In the other case we apply Lemma~\ref{lem:4points1side} to $\cG_R\cup\{C\}$ and to $\cG_B\cup\cL$ instead. Both families are pairwise intersecting. A subfamily with pairwise disjoint traces has a common point, because by Lemma~\ref{lem:side} its members in $\cG_R$ have a common point in $C$, and for $\cG_B\cup\cL$ its members in $\cG_B$ have a common point in $K\subseteq\bigcap\cL$.
\end{proof}

\subsection{Six points via planar homology}\label{sec:six}

For six points, we use, for each class, one point in its region and two points on $\ell$.

\begin{proposition}\label{prop:six}
    There is a point $x_R\in P_R$ such that among the members of $\cG_R$ missing $x_R$, no three have pairwise disjoint traces. Similarly, there is such a point $x_B\in P_B$ for $\cG_B$.
\end{proposition}

\begin{proof}[Proof of $\HD(4,3)\leq6$]
    For any family of intervals on a line, the transversal number equals the maximum number of pairwise disjoint members. So by Proposition~\ref{prop:six}, $x_R$ and two points of $\ell$ pierce $\cG_R$, and $x_B$ and two points of $\ell$ pierce $\cG_B$. As $x_R$ and $x_B$ pierce $\cF\setminus\cG$, these six points pierce $\cF$.
\end{proof}

We prove Proposition~\ref{prop:six} for $\cG_R$. Let $(a_i,b_i,c_i)$, $i=1,\dots,m$, be all triples of members of $\cG_R$ whose traces are pairwise disjoint and lie on $\ell$ in this order from left to right, and let
\[
U_i = (a_i \cup b_i \cup c_i) \cap P_R.
\]
We have to find a point $x_R \in \bigcap_{i=1}^m U_i$ (any point of $P_R$ if $m=0$). By Lemma~\ref{lem:side}, $a_i$, $b_i$, $c_i$ have a common point in $P_R$; in particular, $U_i$ is star-shaped.

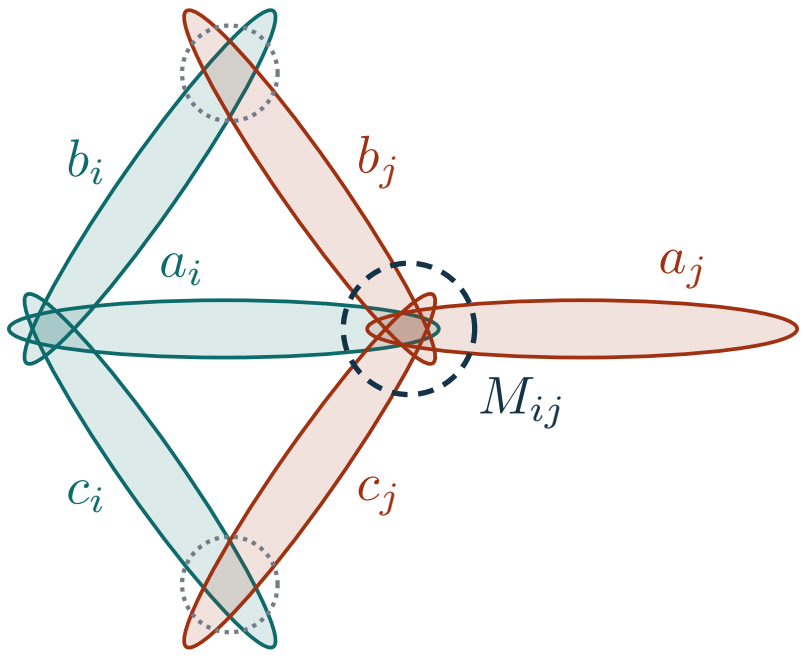
\begin{figure}[htbp]
\centering
\begin{tikzpicture}[font=\small,line join=round]
  \begin{scope}[x=.79cm,y=.79cm]
    \foreach \ang in {0,55,-55}
      \draw[teal,line width=.7pt,fill=teal,fill opacity=.14,rotate=\ang] (1.45,0) ellipse [x radius=1.8,y radius=.24];
    \begin{scope}[shift={(3,0)}]
      \foreach \ang in {0,125,-125}
        \draw[rust,line width=.7pt,fill=rust,fill opacity=.14,rotate=\ang] (1.45,0) ellipse [x radius=1.8,y radius=.24];
    \end{scope}
    \draw[ink,line width=1pt,densely dashed] (3,0) circle [radius=.55];
    \draw[slate,line width=.8pt,densely dotted] (1.5,2.14) circle [radius=.4];
    \draw[slate,line width=.8pt,densely dotted] (1.5,-2.14) circle [radius=.4];
    \node[teal] at (1.1,.5) {$a_i$};
    \node[teal] at (.3,1.4) {$b_i$};
    \node[teal] at (.3,-1.4) {$c_i$};
    \node[rust] at (5.3,.5) {$a_j$};
    \node[rust] at (2.75,1.4) {$b_j$};
    \node[rust] at (2.75,-1.4) {$c_j$};
    \node[ink] at (3.95,-.62) {$M_{ij}$};
  \end{scope}
\end{tikzpicture}
\caption{$U_i=a_i\cup b_i\cup c_i$ and $U_j$ (inside $P_R$). Their intersection has three components; the marked one, $M_{ij}$, is where $a_i$ meets $b_j$ and $c_j$.}
\label{fig:six}
\end{figure}

Helly's theorem remains true for compact contractible planar sets if their intersections are connected~\cite{Helly1930} (see also \cite[Theorem~1.2]{KRZ2005} and \cite[Sections~5 and~6.1]{Tancer2013}), but $U_i \cap U_j$ can be disconnected (Figure~\ref{fig:six}). So it is not enough to know that any three of the sets have a common point; instead, we use the following Helly-type theorem.

\begin{lemma}\label{lem:planar_helly}
    Let $U_1,\dots,U_m$ be contractible open sets in $\bR^2$, and let $M_{ij}$ be a connected component of $U_i\cap U_j$ for each $i<j$. If $M_{ij}\cap M_{ik}\cap M_{jk}\neq\emptyset$ for all $i<j<k$, then $\bigcap_{i=1}^m U_i\neq\emptyset$.
\end{lemma}

\begin{proof}[Proof of Proposition~\ref{prop:six} from Lemma~\ref{lem:planar_helly}]
    For $\varepsilon>0$, let $G^\varepsilon$ be the open $\varepsilon$-neighborhood of $G\cap P_R$, and let $U_i^\varepsilon=a_i^\varepsilon\cup b_i^\varepsilon\cup c_i^\varepsilon$. Each $U_i^\varepsilon$ is star-shaped and hence contractible. We show that $U_1^\varepsilon,\dots,U_m^\varepsilon$ satisfy the assumption of Lemma~\ref{lem:planar_helly} for a suitable choice of $M_{ij}$. Then the $U_i^\varepsilon$ have a common point $x_\varepsilon$, and a limit point of $x_\varepsilon$ as $\varepsilon\to0$ lies in every $U_i$ by the compactness of $U_i$.

    Write $l(G)$ and $r(G)$ for the left and right endpoints of the trace of $G$, and order the triples so that $r(a_1)\leq r(a_2)\leq\dots\leq r(a_m)$. For $i<j$ we have $r(a_i)\leq r(a_j)<l(b_j)<l(c_j)$, so $a_i,b_j,c_j$ have pairwise disjoint traces and a common point in $P_R$. Hence $a_i^\varepsilon\cap(b_j^\varepsilon\cup c_j^\varepsilon)$ is a connected subset of $U_i^\varepsilon\cap U_j^\varepsilon$, and we let $M_{ij}$ be the component containing it.

    Let $i<j<k$. One of $b_j,c_j$ and one of $b_k,c_k$ have disjoint traces. Call them $g\in\{b_j,c_j\}$ and $g'\in\{b_k,c_k\}$. Then $a_i,g,g'$ have pairwise disjoint traces, and so do $a_j,g,g'$. So there are points
    \[
    x\in a_i\cap g\cap g'\cap P_R \quad\text{and}\quad x'\in a_j\cap g\cap g'\cap P_R .
    \]
    By definition, $x\in a_i^\varepsilon\cap g^\varepsilon$ lies in $M_{ij}$, $x\in a_i^\varepsilon\cap g'^\varepsilon$ lies in $M_{ik}$, and $x'\in a_j^\varepsilon\cap g'^\varepsilon$ lies in $M_{jk}$. Moreover, the segment $[x,x']$ lies in $g^\varepsilon\cap g'^\varepsilon\subseteq U_j^\varepsilon\cap U_k^\varepsilon$, so $x\in M_{jk}$ as well. Thus $x\in M_{ij}\cap M_{ik}\cap M_{jk}$.
\end{proof}

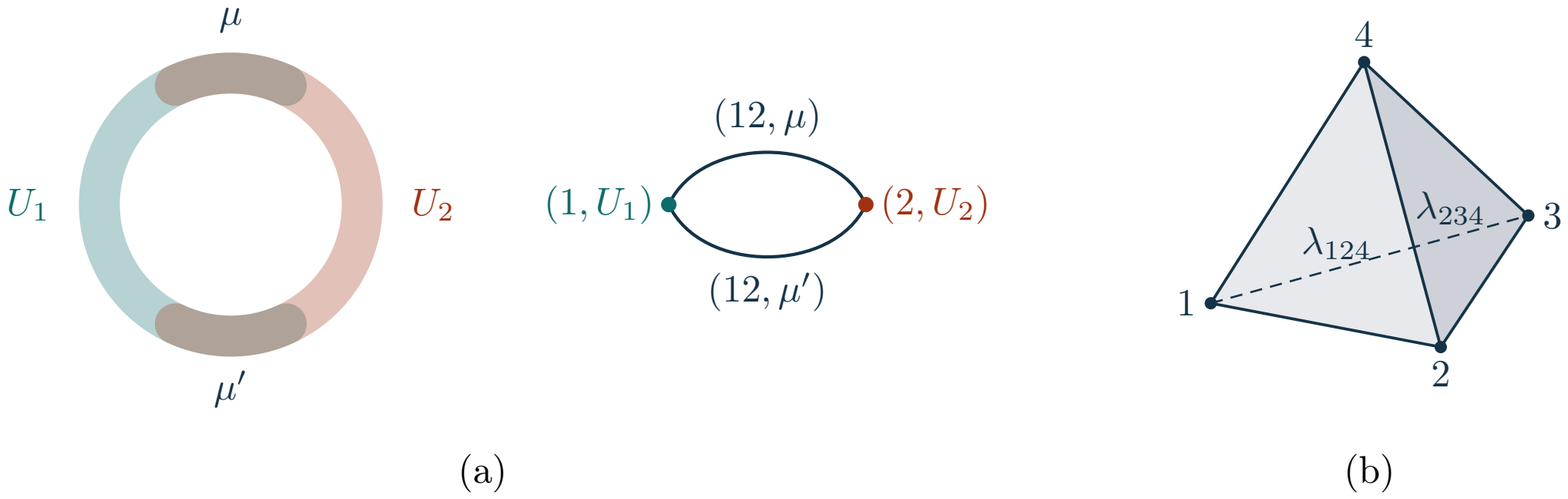
\begin{figure}[htbp]
\centering
\begin{tikzpicture}[font=\small,line join=round,scale=.94,transform shape]
  \begin{scope}
    \draw[teal,line width=10pt,opacity=.3,line cap=round] (65:1.2) arc [start angle=65,end angle=295,radius=1.2];
    \draw[rust,line width=10pt,opacity=.3,line cap=round] (-115:1.2) arc [start angle=-115,end angle=115,radius=1.2];
    \node[teal] at (-1.85,0) {$U_1$};
    \node[rust] at (1.85,0) {$U_2$};
    \node[ink] at (0,1.68) {$\mu$};
    \node[ink] at (0,-1.68) {$\mu'$};
  \end{scope}
  \begin{scope}[shift={(4.9,0)}]
    \coordinate (u) at (-.9,0);
    \coordinate (v) at (.9,0);
    \draw[ink,line width=.8pt] (u) to[bend left=65] node[above] {$(12,\mu)$} (v);
    \draw[ink,line width=.8pt] (u) to[bend right=65] node[below] {$(12,\mu')$} (v);
    \fill[teal] (u) circle (2pt) node[left] {$(1,U_1)$};
    \fill[rust] (v) circle (2pt) node[right] {$(2,U_2)$};
  \end{scope}
  \node at (2.3,-2.45) {(a)};
  \begin{scope}[shift={(10.3,-.15)}]
    \coordinate (p1) at (-1.35,-.75);
    \coordinate (p2) at (.75,-1.15);
    \coordinate (p3) at (1.55,.05);
    \coordinate (p4) at (.05,1.45);
    \fill[slate!14] (p1)--(p2)--(p4)--cycle;
    \fill[slate!30] (p2)--(p3)--(p4)--cycle;
    \draw[ink,line width=.7pt] (p1)--(p2)--(p3)--(p4)--cycle (p2)--(p4);
    \draw[ink,line width=.5pt,densely dashed] (p1)--(p3);
    \foreach \p/\lab/\pos in {p1/1/left,p2/2/below,p3/3/right,p4/4/above}
      \fill[ink] (\p) circle (1.6pt) node[\pos] {$\lab$};
    \node[ink] at (-.2,-.2) {$\lambda_{124}$};
    \node[ink] at (.84,.12) {$\lambda_{234}$};
    \node at (.1,-2.3) {(b)};
  \end{scope}
\end{tikzpicture}
\smallfigurecaption
\caption{(a) Two sets whose intersection has two components $\mu$ and $\mu'$. Their nerve is a single edge and does not see the hole of $U_1\cup U_2$. The multinerve has one edge for each component and is a circle. (b) The inductive step for $S=\{1,2,3,4\}$. The elements $\lambda_{234},\lambda_{134},\lambda_{124},\lambda_{123}$ form a hollow tetrahedron of marked components. A subset of the plane has no room for it, so it is filled by components of $V_{1234}$.}
\label{fig:multinerve}
\end{figure}

It remains to prove Lemma~\ref{lem:planar_helly}. For convex sets, Helly's theorem can be derived from the nerve theorem: the nerve of a family of convex sets has the homology of their union, a planar set has no homology in degrees $\geq2$, and so four or more convex sets in the plane cannot have the boundary of a simplex as their nerve. When intersections are disconnected, the nerve is too coarse (Figure~\ref{fig:multinerve}(a)).
The right substitute was found by Colin de Verdi\`ere, Ginot, and Goaoc~\cite{CDGG2014}, and we use their theorem.

Let $U_1,\dots,U_m$ be open sets in $\bR^2$, and let $V_S=\bigcap_{i\in S}U_i$ for $\emptyset \neq S \subseteq \{1,\dots,m\}$. For $k\geq 0$, let $D_k$ be the $\bQ$-vector space with basis the pairs $(S,\mu)$, where $|S|=k+1$ and $\mu$ is a connected component of $V_S$. For $S=\{i_0<\dots<i_k\}$ with $k \geq 1$, let
\[
d(S,\mu) = \sum_{j=0}^k (-1)^j (S\setminus i_j,\mu_j),
\]
where $\mu_j$ is the component of $V_{S \setminus i_j}$ containing $\mu$. Then $d^2=0$. If all $V_S$ are connected, then $D_*$ is the simplicial chain complex of the nerve of $\{U_i\}$. In general, a set $S$ contributes one simplex for each component of $V_S$. The resulting object is called the \emph{multinerve}~\cite{CDGG2014}, and $D_*$ is its chain complex. For a set $S$ of indices, the basis elements $(T,\mu)$ with $T \subseteq S$ span the subcomplex $D_*(S)$, which is the complex $D_*$ of the subfamily $\{U_i\}_{i\in S}$.

\begin{theorem}[Homological multinerve theorem~\cite{CDGG2014}]\label{thm:multinerve}
    If $H_k(V_S;\bQ)=0$ for all $k\geq1$ and all $S$, then $H_k(D_*)\cong H_k(U_1\cup\dots\cup U_m;\bQ)$ for all $k\geq1$.
\end{theorem}

\begin{proof}[Proof of Lemma~\ref{lem:planar_helly}]
    A closed curve in $V_S$ lies in the contractible set $U_i$ for each $i\in S$, so it does not wind around any point outside $U_i$. Hence it winds around no point outside $V_S$ and is therefore a boundary in $V_S$. Thus $H_1(V_S;\bQ)=0$, and $V_S$ has trivial homology in degrees $\geq2$ as an open subset of $\bR^2$.
    So Theorem~\ref{thm:multinerve} applies to every subfamily $\{U_i\}_{i\in S}$, and since the union of the subfamily is again an open subset of the plane, we obtain
    \begin{equation}\label{eq:fill}
        H_k(D_*(S))=0 \quad\text{for all $k\geq2$ and all $S$.}
    \end{equation}
    The rest of the proof is formal.

    Say that an element of $D_{|S|-1}$ is \emph{over $S$} if it is a linear combination of basis elements $(S,\mu)$ whose coefficients sum to $1$. If there is such an element, then $V_S\neq\emptyset$. We construct elements $\lambda_S$ over $S$, for all nonempty $S=\{i_0<\dots<i_k\}$, such that
    \begin{equation}\label{eq:lift}
        d\lambda_S=\sum_{j=0}^{k}(-1)^j\lambda_{S\setminus i_j} \quad\text{whenever $k\geq1$.}
    \end{equation}
    The existence of $\lambda_S$ for $S=\{1,\dots,m\}$ proves the lemma.

    Let $\lambda_i=(i,U_i)$, $\lambda_{ij}=(ij,M_{ij})$, and $\lambda_{ijk}=(ijk,\mu)$, where $\mu$ is the component of $V_{ijk}$ containing a point of $M_{ij}\cap M_{ik}\cap M_{jk}$. Then~\eqref{eq:lift} holds for $\lambda_{ij}$, and for $\lambda_{ijk}$ by the choice of $\mu$. Now let $|S|\geq4$, and suppose that $\lambda_T$ has been constructed for all nonempty proper subsets $T$ of $S$. Let $z$ be the right-hand side of~\eqref{eq:lift}. Then $dz=0$: by~\eqref{eq:lift} for the sets $S\setminus i_j$, every $\lambda_{S\setminus\{i,i'\}}$ appears in $dz$ twice, with opposite signs. So $z$ is a cycle of degree $|S|-2\geq2$ in $D_*(S)$. It is a hollow simplex made of marked components (Figure~\ref{fig:multinerve}(b)), and by~\eqref{eq:fill} it can be filled: $z=dy$ for some $y=\sum_\mu c_\mu\,(S,\mu)$. The coefficients of the basis elements of the form $(S\setminus i_0,\nu)$ sum to $\sum_\mu c_\mu$ in $dy$, and to $1$ in $z$, because $\lambda_{S\setminus i_0}$ is over $S\setminus i_0$. So $y$ is over $S$, and we let $\lambda_S=y$.
\end{proof}

\subsection{Five points via Brouwer's fixed-point theorem}\label{sec:five}

In the six-point proof, the region points $x_R$ and $x_B$ are chosen first and independently, and each class then needs two points of $\ell$. To save one point, we choose $x_R$, $x_B$, and three points of $\ell$ simultaneously.

We first record the fixed-point lemma driving the five-point proof.

\begin{lemma}\label{lem:fixedpoint}
    Let $Y$ be a triangulated convex polytope, and assign to each vertex $v$ a nonempty convex set $C_v\subseteq Y$ such that for every face $\sigma$, the sets $C_v$ ($v\in\sigma$) have a common point. Then some $C_v$ intersects a face containing $v$.
\end{lemma}

\begin{proof}
    For each face $\sigma$, choose a point $z_\sigma \in \bigcap_{v\in\sigma}C_v$. Define a continuous map $f:Y\to Y$ by sending the barycenter of each face $\sigma$ to $z_\sigma$ and extending affinely over the simplices of the barycentric subdivision. By Brouwer's fixed-point theorem~\cite{Brouwer1911}, $f$ has a fixed point $y$, lying in some simplex $(\sigma_0\subsetneq \dots\subsetneq \sigma_k)$ of the barycentric subdivision. Choose any vertex $v \in \sigma_0$. Then $v \in \sigma_i$, hence $z_{\sigma_i} \in C_v$ for all $i$. Since $y=f(y)$ is a convex combination of $z_{\sigma_0},\dots,z_{\sigma_k}$, we get $y \in C_v \cap \sigma_k$.
\end{proof}

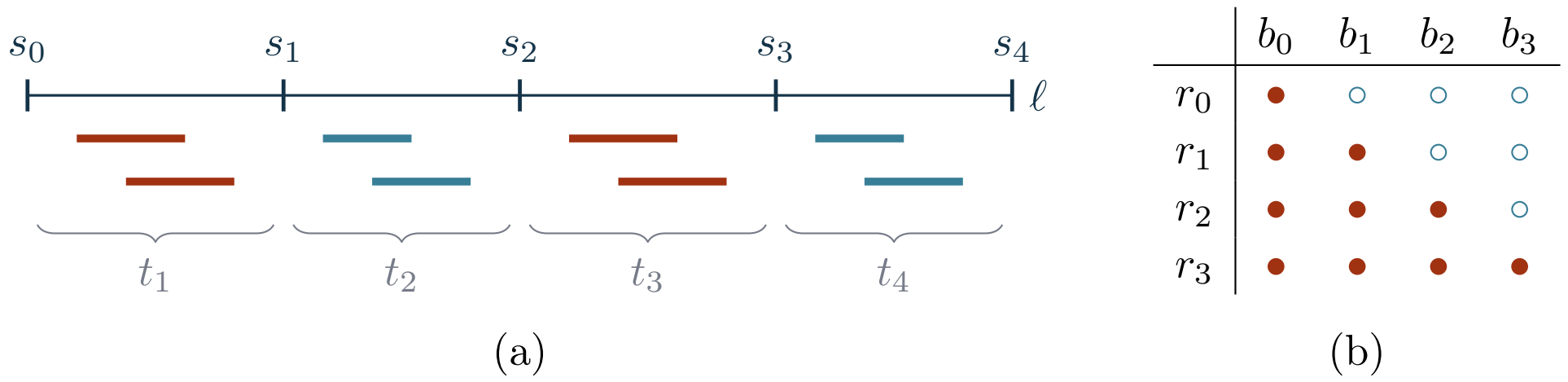
\begin{figure}[htbp]
\centering
\begin{tikzpicture}[font=\small,line join=round]
  \begin{scope}[x=.8cm]
    \draw[ink,line width=.6pt] (0,0)--(10,0) node[right] {$\ell$};
    \foreach \x/\lab in {0/s_0,2.6/s_1,5/s_2,7.6/s_3,10/s_4}
      \draw[ink,line width=.9pt] (\x,-.13)--(\x,.13) node[above] {$\lab$};
    \foreach \a/\b/\g in {0/2.6/1,2.6/5/2,5/7.6/3,7.6/10/4}
      \draw[slate,decorate,decoration={brace,mirror,amplitude=4pt}] (\a+.1,-1.05)--(\b-.1,-1.05) node[midway,below=4pt] {$t_{\g}$};
    \foreach \a/\b/\y in {.5/1.6/-.35,1.0/2.1/-.7,5.5/6.6/-.35,6.0/7.1/-.7}
      \draw[rust,line width=1.8pt] (\a,\y)--(\b,\y);
    \foreach \a/\b/\y in {3.0/3.9/-.35,3.5/4.5/-.7,8.0/8.9/-.35,8.5/9.5/-.7}
      \draw[cyan!52!black,line width=1.8pt] (\a,\y)--(\b,\y);
    \node at (5,-2.1) {(a)};
  \end{scope}
  \begin{scope}[shift={(10.8,-.45)}]
    \node at (0,0) {$\displaystyle
    \renewcommand{\arraystretch}{1.1}
    \begin{array}{c|cccc}
         & b_0 & b_1 & b_2 & b_3 \\ \hline
     r_0 & \color{rust}\bullet & \color{cyan!52!black}\circ & \color{cyan!52!black}\circ & \color{cyan!52!black}\circ \\
     r_1 & \color{rust}\bullet & \color{rust}\bullet & \color{cyan!52!black}\circ & \color{cyan!52!black}\circ \\
     r_2 & \color{rust}\bullet & \color{rust}\bullet & \color{rust}\bullet & \color{cyan!52!black}\circ \\
     r_3 & \color{rust}\bullet & \color{rust}\bullet & \color{rust}\bullet & \color{rust}\bullet
    \end{array}$};
    \node at (0,-1.65) {(b)};
  \end{scope}
\end{tikzpicture}
\smallfigurecaption
\caption{(a) Three points $s_1,s_2,s_3$ of $\ell$ and the lengths $t_1,\dots,t_4$ of the four gaps. On a face falling under~\ref{it:R3}, each gap contains the traces of two missed members of one class (drawn below $\ell$; here the gaps are red, blue, red, blue). (b) A full dot marks the pairs $r\in\cR$, $b\in\cB$ meeting on the red side, an empty dot those meeting on the blue side. Since the rows are nested, either some row is empty or, as here, some column is full: $b_0$ meets all of $\cR$ on the red side.}
\label{fig:five}
\end{figure}

\begin{proof}[Proof of $\HD(4,3)\leq5$]
    Identify a segment of $\ell$ containing all traces in its interior with $[0,1]$. Three points $0\leq s_1\leq s_2\leq s_3\leq 1$ cut it into four \emph{gaps} $(s_{g-1},s_g)$, $g=1,\dots,4$, where $s_0=0$ and $s_4=1$. We encode them by the vector $t=(t_1,\dots,t_4)$ of the lengths of the gaps, a point of the simplex $\Delta^3$ (Figure~\ref{fig:five}(a)). Let
    \[
    Y=\Delta^3\times P_R\times P_B ,
    \]
    a convex polytope of dimension at most $7$. A point $y=(t,x_R,x_B)$ of $Y$ stands for the five points $s_1,s_2,s_3,x_R,x_B$. Since $x_R$ and $x_B$ pierce $\cF\setminus\cG$, it suffices to find $y$ whose five points pierce $\cG$. Suppose that there is none. Then every $y\in Y$ \emph{fails at} some pair $(G,g)\in \cG \times\{1,2,3,4\}$, meaning that $G$ contains neither $x_R$ nor $x_B$ and its trace lies in the open gap $g$. Since failing at $(G,g)$ is an open condition, by the Lebesgue number lemma there is a triangulation $\Theta$ of $Y$ such that every vertex $v$ has a pair $(G_v,g_v)$ at which all points of all faces containing $v$ fail. We say that $G_v$ \emph{appears} in the gap $g_v$ on the faces containing $v$. All points of a face $\sigma$ fail at the pairs of all vertices of $\sigma$.

    For $G\in\cG$, write $\{x_R\in G\}$ for the set of points $(t,x_R,x_B)\in Y$ with $x_R\in G$, and define $\{x_B\in G\}$ and $\{t_g=0\}$ similarly.

    \smallskip
    To each face $\sigma$ of $\Theta$ we assign a nonempty convex set $C_\sigma\subseteq Y$ that is disjoint from all faces containing $\sigma$, by the first of the following rules that applies, and call $C_\sigma$ the \emph{request} of $\sigma$.
    \begin{enumerate}[label=\textup{(R\arabic*)}]
        \item\label{it:R1} Some gap does not appear on $\sigma$. Then choose an appearing gap $g$ and set $C_\sigma=\{t_g=0\}$.
        \item\label{it:R2} For some gap and some class, exactly one member $G$ of the class appears on $\sigma$ in the gap. Then set $C_\sigma=\{x_R\in G\}$ if $G\in\cG_R$, and $C_\sigma=\{x_B\in G\}$ if $G\in\cG_B$.
        \item\label{it:R3} Otherwise all four gaps appear on $\sigma$, each with at least two members of one class. As $\sigma$ has at most eight vertices, it has exactly eight, and in each gap exactly two members appear, both of the same class. We call the gap red or blue accordingly. If all gaps are red, set $C_\sigma=\{x_B\in G\}$ for any $G$ appearing on $\sigma$, and if all gaps are blue, set $C_\sigma=\{x_R\in G\}$. Otherwise let $\cR$ and $\cB$ be the sets of members of $\cG_R$ and of $\cG_B$ appearing on $\sigma$. Any $r\in\cR$ and $b\in\cB$ appear in different gaps, so they have disjoint traces. Let
        \[
        N(r)=\{b\in\cB: r\cap b \text{ lies on the red side}\}.
        \]
        These sets are nested: if $b\in N(r)\setminus N(r')$ and $b'\in N(r')\setminus N(r)$, then $r\,b\,r'\,b'$ would be an alternating $4$-cycle, contradicting Observation~\ref{obs:noalt}. Choose $r_0\in\cR$ with $N(r_0)$ minimal (Figure~\ref{fig:five}(b)). If $N(r_0)=\emptyset$, then $r_0$ meets every $b\in\cB$ on the blue side, and we let $C_\sigma=\{x_B\in r_0\}$. Otherwise choose $b_0\in N(r_0)$; then $b_0$ meets every $r\in\cR$ on the red side, and we let $C_\sigma=\{x_R\in b_0\}$.
    \end{enumerate}
    In each case $C_\sigma$ is disjoint from the faces containing $\sigma$: on such a face the gap $g$ in~\ref{it:R1} contains a trace, and the member $G$, $r_0$, or $b_0$ in~\ref{it:R2} and~\ref{it:R3} contains neither $x_R$ nor $x_B$.

    \smallskip
    \noindent\emph{Compatibility.}
    Let $\sigma_0\subsetneq\dots\subsetneq\sigma_k$ be faces of $\Theta$. We claim that $C_{\sigma_0},\dots,C_{\sigma_k}$ have a common point. As $Y$ is a product, we can treat the requests on $t$, on $x_R$, and on $x_B$ separately.

    The requests on $t$ come from~\ref{it:R1}. A gap appearing on a face appears on all larger faces. So all gaps requested to be closed appear on the largest $\sigma_i$ falling under~\ref{it:R1}, some gap $g'$ does not appear there, and the point $t$ with $t_{g'}=1$ fulfills all these requests.

    Consider the requests on $x_R$; those on $x_B$ are symmetric. If $\sigma_i\subsetneq\sigma_j$ request $\{x_R\in G\}$ and $\{x_R\in G'\}$ by~\ref{it:R2}, then $G,G'\in\cG_R$ both appear on $\sigma_j$, and if $G\neq G'$, they appear there in different gaps, because $G'$ is alone in its gap and class. So the members requested by~\ref{it:R2} belong to $\cG_R$ and have pairwise disjoint traces; in particular, they pairwise intersect on the red side. A request on $x_R$ by~\ref{it:R3} can only come from $\sigma_k$. If all gaps of $\sigma_k$ are blue, there is no other request on $x_R$, since no member of $\cG_R$ appears on $\sigma_k$. If the request is $\{x_R\in b_0\}$, then the members requested by~\ref{it:R2} belong to $\cR$; they appear in red gaps and $b_0$ in a blue gap, so their traces are disjoint from that of $b_0$, and they intersect $b_0$ on the red side by the choice of $b_0$. In all cases, the members into which $x_R$ is requested have pairwise disjoint traces and pairwise intersect on the red side, so they have a common point in $P_R$ by Observation~\ref{obs:oneside}. (For a request $\{x_B\in r_0\}$, the symmetric argument uses $N(r_0)=\emptyset$.)

    \smallskip
    Thus the barycentric subdivision of $\Theta$, with the set $C_\sigma$ assigned to the barycenter of $\sigma$, satisfies the hypothesis of Lemma~\ref{lem:fixedpoint}. By the lemma, some $C_\sigma$ intersects a simplex of the barycentric subdivision which has the barycenter of $\sigma$ as a vertex. Such a simplex lies in a face of $\Theta$ containing $\sigma$, a contradiction.
\end{proof}

The count behind the number five is visible in~\ref{it:R3}: a failure that cannot be repaired by the simple rules~\ref{it:R1} and~\ref{it:R2} needs two missed members in each of the four gaps, hence eight vertices, and a face of $\Theta$ has that many only if it is of full dimension $7=3+2+2$. It is also there that the $(4,3)$ property enters once more, through Observation~\ref{obs:noalt}.

\section*{Declaration of Use of AI}

The upper bounds from $9$ to $6$ were obtained by several Codex sessions with GPT 6 Astra and GPT 6 Sol, Claude Code sessions with Fable 5.1 and Opus 5, GPT 6-Pro in chat, and Dots with coordination and few mathematical guidance of the author. The remaining improvements to the bounds and simplifications of the proofs came from GPT 6-Pro in chat, several Codex, Claude Code, and Antigravity sessions, and Dots, under the coordination, guidance and interaction with the author. Gemini Neon and Opus 5.5 is used for improving the presentation, and Fable 5.2 and Astra 6.2 is used for drawing TikZ diagrams. The author verified all the results and takes responsibility for the content of the paper.

\bibliographystyle{amsplain}

\appendix

\section{Proof of Lemma~\ref{lem:interval}}\label{app:interval}

Let $V$ be the given family of intervals, which we may take to be closed, as traces are. Two intervals \emph{meet} if they intersect, so the edges of $G$ are exactly the pairs of intervals that do not meet. The geometry enters only through the following observation.

\begin{observation}\label{obs:leftmost}
    Let $s$ be an interval whose right endpoint is leftmost in a finite family of intervals. Then all intervals of the family meeting $s$ share a point. Consequently,
    \begin{enumerate}[label=\textup{(\roman*)}]
        \item if $a,a'$ are disjoint intervals and $b,b'$ are disjoint intervals, then one of $a,a'$ is disjoint from one of $b,b'$, and
        \item there are no intervals $x_1,\dots,x_5$ such that $x_i$ is disjoint from $x_{i+1}$ and meets $x_{i+2}$ for every $i$, with indices modulo $5$.
    \end{enumerate}
\end{observation}

\begin{proof}
    Every interval of the family meeting $s$ contains the right endpoint of $s$. In a counterexample to (i) or (ii), however, each of the intervals involved meets two others that are disjoint from each other.
\end{proof}

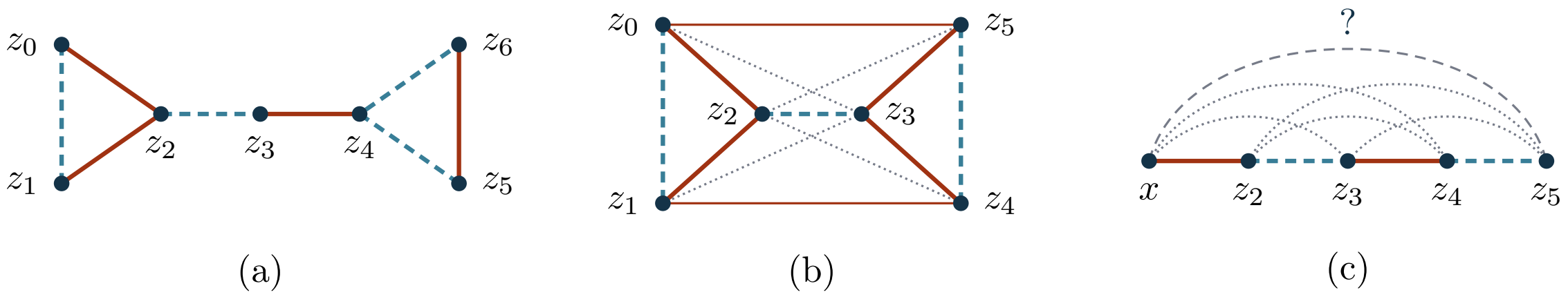
\begin{figure}[htbp]
\centering
\begin{tikzpicture}[x=.95cm,y=.95cm,font=\small,
    vtx/.style={circle,fill=ink,inner sep=1.5pt},
    redge/.style={draw=rust,line width=1.2pt},
    bedge/.style={draw=cyan!52!black,line width=1.2pt,densely dashed},
    meet/.style={draw=slate,line width=.6pt,densely dotted}]
  \begin{scope}
    \foreach \i/\px/\py in {0/0/.7,1/0/-.7,2/1/0,3/2/0,4/3/0,5/4/-.7,6/4/.7}
      \coordinate (a\i) at (\px,\py);
    \draw[bedge] (a0)--(a1) (a2)--(a3) (a5)--(a4)--(a6);
    \draw[redge] (a0)--(a2)--(a1) (a3)--(a4) (a5)--(a6);
    \foreach \i/\p in {0/left,1/left,2/below,3/below,4/below,5/right,6/right}
      \node[vtx,label={\p:$z_\i$}] at (a\i) {};
    \node at (2,-1.6) {(a)};
  \end{scope}
  \begin{scope}[xshift=5.75cm]
    \foreach \i/\px/\py in {0/0/.9,1/0/-.9,2/1/0,3/2/0,4/3/-.9,5/3/.9}
      \coordinate (b\i) at (\px,\py);
    \draw[meet] (b0)--(b3)--(b1) (b4)--(b2)--(b5);
    \draw[redge,line width=.6pt] (b0)--(b5) (b1)--(b4);
    \draw[bedge] (b0)--(b1) (b2)--(b3) (b4)--(b5);
    \draw[redge] (b0)--(b2)--(b1) (b4)--(b3)--(b5);
    \foreach \i/\p in {0/left,1/left,2/left,3/right,4/right,5/right}
      \node[vtx,label={\p:$z_\i$}] at (b\i) {};
    \node at (1.5,-1.6) {(b)};
  \end{scope}
  \begin{scope}[xshift=10.4cm,yshift=-.45cm]
    \foreach \i in {1,...,5} \coordinate (c\i) at (\i-1,0);
    \draw[meet] (c1) to[bend left=50] (c3) (c2) to[bend left=50] (c4) (c3) to[bend left=50] (c5);
    \draw[meet] (c1) to[bend left=62] (c4) (c2) to[bend left=62] (c5);
    \draw[meet,dash pattern=on 3pt off 2pt] (c1) to[bend left=75] node[above,ink] {?} (c5);
    \draw[redge] (c1)--(c2) (c3)--(c4);
    \draw[bedge] (c2)--(c3) (c4)--(c5);
    \node[vtx,label=below:$x$] at (c1) {};
    \foreach \i in {2,...,5} \node[vtx,label=below:$z_\i$] at (c\i) {};
    \node at (2,-1.1) {(c)};
  \end{scope}
\end{tikzpicture}
\smallfigurecaption
\caption{Red edges are solid, blue edges are dashed, and dotted lines join intervals that meet. (a) A conflict with $m=6$: the walk $z_0z_1\cdots z_6$ is alternating, $z_2$ is the apex of $z_0z_1z_2$, and $z_4$ is the apex of $z_4z_5z_6$. (b) In a shortest conflict with $m=5$, two further red edges (thin) close an alternating $4$-cycle. (c) In a shortest conflict with $m\geq6$, these five intervals cannot exist, whether or not $x$ meets $z_5$.}
\label{fig:conflict}
\end{figure}

We must color the vertices red and blue so that every edge has an endpoint of its own color; the two color classes are then $V_R$ and $V_B$. Say that a triangle $xyz$ of $G$ has \emph{apex} $z$ if $xz$ and $yz$ have the same color and $xy$ has the other one; thus a triangle is monochromatic or has exactly one apex. A walk $z_0z_1\cdots z_m$ in $G$ is \emph{alternating} if any two consecutive edges of it have different colors. It is \emph{forcing} if in addition $m\geq2$ and $z_2$ is the apex of the triangle $z_0z_1z_2$; we then say that it \emph{forces} $z_m$ to the color of its last edge $z_{m-1}z_m$. Indeed, in any coloring as above some endpoint of $z_0z_1$ has the color of $z_0z_1$, so $z_2$ must have the color of $z_1z_2$, then $z_3$ must have the color of $z_2z_3$, and so on. Finally, a \emph{conflict} is a walk such that both it and its reverse are forcing; see Figure~\ref{fig:conflict}(a).

\begin{lemma}\label{lem:noconflict}
    If $G$ does not contain an alternating $4$-cycle, then $G$ has no conflict.
\end{lemma}

\begin{proof}[Proof of Lemma~\ref{lem:interval}, assuming Lemma~\ref{lem:noconflict}]
    Let $F$ be the set of vertices that are forced by some forcing walk. If two forcing walks forced the same vertex to different colors, then the first walk followed by the reverse of the second would be a conflict. So each $v\in F$ is forced to only one color, and we give it this color. If an edge $vy$ does not have the color of $v\in F$, then a walk forcing $v$, extended by $y$, forces $y$ to the color of $vy$. Hence every edge with an endpoint in $F$ has an endpoint of its own color.

    It remains to color $U=V\setminus F$, which we may assume to be nonempty. A triangle with apex $z$ is a forcing walk that forces $z$, so all triangles of $G[U]$ are monochromatic. Let $s$ be an interval of $U$ whose right endpoint is leftmost, let $P\ni s$ consist of the intervals of $U$ meeting $s$, and let $Q=U\setminus P$ be the set of neighbors of $s$ in $U$. By Observation~\ref{obs:leftmost}, no edge joins two vertices of $P$. If $xy$ is an edge with $x,y\in Q$, then the triangle $sxy$ is monochromatic. Hence, if $Q$ contained both a red edge $xy$ and a blue edge $x'y'$, then no edge could join $\{x,y\}$ to $\{x',y'\}$, as it would form a non-monochromatic triangle with $s$; this contradicts Observation~\ref{obs:leftmost}(i). So all edges inside $Q$ have the same color. We give this color to all of $Q$ and the other color to all of $P$. Then every edge inside $U$ has an endpoint of its own color, since it lies inside $Q$ or joins $P$ to $Q$.
\end{proof}

\begin{proof}[Proof of Lemma~\ref{lem:noconflict}]
    If the edges of a closed walk $abcd$ in $G$ alternate in color, then $a\neq c$ and $b\neq d$, because the two edges at each vertex differ in color. So such a closed walk would be an alternating $4$-cycle, and does not exist.

    Suppose that $G$ has a conflict, and let $z_0z_1\cdots z_m$ be a shortest one. As a triangle has at most one apex, $m\geq3$. Without loss of generality, assume that $z_1z_2$ is red. Then $z_iz_{i+1}$ is red for odd $i$ and blue for even $i$, the edge $z_0z_2$ is red, and $z_{m-2}z_m$ has the color of $z_{m-2}z_{m-1}$. If $m=3$, then $z_1z_3$ is red and the closed walk $z_0z_1z_3z_2$ alternates. So $m\geq4$, and then swapping $z_0$ with $z_1$, swapping $z_{m-1}$ with $z_m$, or reversing the walk gives again a shortest conflict; we refer to this as \emph{symmetry}. Let $A=\{z_0,z_1\}$ and $Z=\{z_{m-1},z_m\}$.

    \smallskip
    \noindent\textup{(1)} \emph{For $1\leq i\leq m-3$, the intervals $z_i$ and $z_{i+2}$ meet. Hence, by symmetry, $z_3$ meets both intervals of $A$, and $z_{m-3}$ meets both intervals of $Z$.}
    Suppose that $z_iz_{i+2}$ is an edge. The triangle $z_iz_{i+1}z_{i+2}$ is not monochromatic and its apex is not $z_{i+1}$, since the walk is alternating. If its apex is $z_{i+2}$, then $z_iz_{i+1}\cdots z_m$ is a conflict, and if its apex is $z_i$, then $z_0z_1\cdots z_{i+2}$ is a conflict. Both are shorter, a contradiction.

    \smallskip
    \noindent\emph{Case $m=4$.} By (1), $z_3$ meets both intervals of $A$, and by symmetry so does $z_4$. As $z_0z_1$ and $z_3z_4$ are edges, this contradicts Observation~\ref{obs:leftmost}(i).

    \smallskip
    \noindent\emph{Case $m=5$} (Figure~\ref{fig:conflict}(b)). By (1), $z_3$ meets both intervals of $A$, and $z_2$ meets both intervals of $Z$. Every edge $xy$ with $x\in A$ and $y\in Z$ is red, since otherwise the closed walk $xz_2z_3y$ alternates. No $x\in A$ meets both intervals of $Z$, since otherwise the disjoint pairs $\{x,z_2\}$ and $Z$ contradict Observation~\ref{obs:leftmost}(i); likewise, no $y\in Z$ meets both intervals of $A$. Thus every interval of $A$ is disjoint from some interval of $Z$ and vice versa, so we can write $A=\{x,x'\}$ and $Z=\{y,y'\}$ so that $xy$ and $x'y'$ are edges. Both are red, and the closed walk $xx'y'y$ alternates.

    \smallskip
    \noindent\emph{Case $m\geq6$} (Figure~\ref{fig:conflict}(c)). We need two more facts.

    \smallskip
    \noindent\textup{(2)} \emph{Some $x\in A$ meets $z_4$.}
    An edge from $z_4$ to an interval $x'\in A$ must be red, since otherwise the closed walk $x'z_2z_3z_4$ alternates. So if both $z_0z_4$ and $z_1z_4$ were edges, then $z_4$ would be the apex of $z_0z_1z_4$, and $z_0z_1z_4z_5\cdots z_m$ would be a shorter conflict (here we use $m\geq6$, so that the last three vertices are unchanged).

    \smallskip
    \noindent\textup{(3)} \emph{We may assume that $z_5$ meets $z_2$.}
    If $m=6$, then by (2) applied to the reversed walk, some interval of $Z=\{z_5,z_6\}$ meets $z_2$, and we swap $z_5$ with $z_6$ if necessary. If $m\geq7$ and $z_2z_5$ is an edge, then either it is red and the closed walk $z_2z_3z_4z_5$ alternates, or it is blue and $z_0z_1z_2z_5z_6\cdots z_m$ is a shorter conflict.

    \smallskip
    Now let $x$ be as in (2). Each of the intervals $x,z_2,z_3,z_4,z_5$ is disjoint from the next one, while $x$ meets $z_3$ and $z_4$, $z_2$ meets $z_4$ and $z_5$, and $z_3$ meets $z_5$, by (1)--(3). If $x$ and $z_5$ are disjoint, this contradicts Observation~\ref{obs:leftmost}(ii). If they meet, then the disjoint pairs $\{x,z_2\}$ and $\{z_4,z_5\}$ contradict Observation~\ref{obs:leftmost}(i).
\end{proof}

\end{document}